\documentclass[11pt,letterpaper]{article}
\usepackage[T1]{fontenc}
\usepackage{lmodern}
\usepackage[margin=0.90in,top=0.88in,bottom=0.89in,headheight=22.5pt,headsep=12pt,footskip=29pt]{geometry}
\usepackage{amsmath,amssymb,amsthm,mathtools}
\usepackage{graphicx,xcolor,booktabs,array,placeins,float,caption}
\usepackage{microtype,fancyhdr,titlesec,needspace}
\usepackage[numbers,sort&compress]{natbib}
\usepackage[hidelinks,bookmarksnumbered]{hyperref}
\hypersetup{pdftitle={On the sign and scale of diagonal shifts in Newton's method for multilinear systems},pdfauthor={Parisa Tayerani, Mahmood Mousavi}}
\renewcommand{\headrule}{\hbox to\headwidth{\color{black}\leaders\hrule height .35pt\hfill}}
\fancypagestyle{firstpage}{\fancyhf{}
\fancyfoot[C]{\small\thepage}}
\titleformat{\section}{\large\bfseries}{\thesection.}{.52em}{}
\titleformat{\subsection}{\normalsize\bfseries}{\thesubsection}{.52em}{}
\titleformat{\subsubsection}{\normalsize\itshape}{\thesubsubsection}{.52em}{}
\titlespacing*{\section}{0pt}{12pt plus 3pt minus 2pt}{5pt}
\titlespacing*{\subsection}{0pt}{9pt plus 3pt minus 2pt}{4pt}
\titlespacing*{\subsubsection}{0pt}{8pt}{3pt}
\titlespacing*{\paragraph}{0pt}{5pt plus 1pt minus 1pt}{.8em}
\newtheorem{theorem}{Theorem}
\newtheorem{proposition}[theorem]{Proposition}
\newtheorem{lemma}[theorem]{Lemma}

\theoremstyle{definition}
\newtheorem{definition}[theorem]{Definition}

\newif\ifmarked\markedfalse   
\definecolor{revisionred}{RGB}{190,12,23}
\newcommand{\chgcolor}{\ifmarked\color{revisionred}\fi}
\DeclareRobustCommand{\chg}[1]{{\chgcolor#1}}
\newenvironment{added}{\par\begingroup\chgcolor}{\par\endgroup}
\newcommand{\redlabel}{\ifmarked\captionsetup{labelfont={bf,color=revisionred}}\fi}
\newcommand{\R}{\mathbb{R}}
\newcommand{\one}{\mathbf{1}}
\newcommand{\diag}{\operatorname{diag}}
\newcommand{\sgn}{\operatorname{sgn}}
\newcommand{\cA}{\mathcal{A}}
\newcommand{\cB}{\mathcal{B}}
\newcommand{\cI}{\mathcal{I}}
\newcommand{\err}{E_{\infty}}
\newcommand{\Rrel}{R_2}
\newcommand{\bstar}{b^{(1)}}
\newcommand{\Fig}[4][1]{%
\begin{figure}[H]\centering
\includegraphics[width=#1\linewidth]{figures/#2.pdf}
\caption{#3}\label{#4}\end{figure}}

\newcommand{\NewFig}[4][1]{%
\begin{figure}[H]\redlabel\centering
\includegraphics[width=#1\linewidth]{figures/#2.pdf}
\caption{\chg{#3}}\label{#4}\end{figure}}

\newcommand{\paperTitle}{On the sign and scale of diagonal shifts in Newton's method for multilinear systems}
\title{\paperTitle}
\author{Parisa Tayerani and Mahmood Mousavi\\School of Engineering, Embry-Riddle Aeronautical University, Daytona Beach, FL 32114, USA}
\date{}
\begin{document}
\thispagestyle{firstpage}
\begin{center}
{\fontsize{18}{21.7}\selectfont\bfseries\paperTitle\par}
\vspace{10pt}
{\large Parisa Tayerani\textsuperscript{1} and Mahmood Mousavi\textsuperscript{1,*}\par}
\vspace{2pt}
{\small\itshape\textsuperscript{1}School of Engineering, Embry-Riddle Aeronautical University, Daytona Beach, FL 32114, USA\par}
\vspace{2pt}
{\small\textsuperscript{*}Corresponding author: \href{mailto:mousavs1@erau.edu}{mousavs1@erau.edu}\par}
\end{center}
\section*{Abstract}
\noindent
A Newton iteration can satisfy a stringent residual tolerance at a root whose sign differs from that of the desired solution. For the multilinear system $F(x)=\cA x^{m-1}-b=0$, weighting row $i$ by $e^{x_i}$ yields the shifted Jacobian $J(x)+\diag(F(x))$ after row scaling. This exponentially weighted (EW) matrix is invertible at the origin for $m\ge3$ and $b>0$, yet a positive start can still converge to a negative solution. For a semi-symmetric strong M-tensor with positive solution $\one$, EW converges from all sufficiently small positive starts to $-\one$ for odd $m$ and to $+\one$ for $m=4$, and this sign selection persists under small perturbations of $b$. Along an invariant line, a specific target magnitude makes the second linear system inconsistent. In two sparse families with nonuniform solutions and dimensions up to 512, all 432 EW runs at orders three and five passed the residual test near the negative solution. In dense order-three tests, unconstrained trust-region and Levenberg--Marquardt iterations reached mixed-sign endpoints from small positive starts. Comparisons with a nonnegative diagonal shift and a positive homotopy separate the effects of sign, scale and initialization on root selection. \chg{When the 640 Newton and EW runs of two dense studies were repeated, 37 classifications changed; all 37 lie on paths where the predicted rounding error reached the size of the iterate.}
\par\smallskip
\noindent\textit{Keywords}\enspace Newton's method, multilinear systems, M-tensors, diagonal shift, sign consistency\par
\noindent\textit{MSC 2020}\enspace 65H10, 15A69

\section{Introduction}\label{sec:intro}
When the degree $m-1$ of a multilinear system is even, a positive solution and its negative counterpart have identical residuals. Newton's method can converge quadratically to either root, so the local convergence rate and final residual alone do not identify which root the early steps selected. Consider
\begin{equation}\label{eq:mls}
  F(x)=\cA x^{m-1}-b=0,
\end{equation}
where $\cA$ is a strong M-tensor of order $m\ge3$ and $b>0$. These conditions guarantee a unique positive solution $x^\ast$ \cite{DingWei2016}. We seek $x^\ast$ from a positive starting point while allowing intermediate iterates to leave the positive orthant. Near a simple root, Newton's method converges at least quadratically when $J=F'$ is locally Lipschitz continuous \cite{DennisSchnabel1996,Deuflhard2011,StoerBulirsch2002}. Near the origin, however, the homogeneity relation $J(\tau w)=\tau^{m-2}J(w)$ in \eqref{eq:mls} means a small positive start can produce a very large first step, and adding a diagonal shift alters both the length and the direction of that step, changing which root is reached.

Wu \cite{Wu2000} applied Newton's method to $e^{px}f(x)$ for fixed $p$, obtaining the step $-f/(f'+pf)$, which remains defined at $f'=0$ whenever $pf\ne0$. As Kou and Li \cite{KouLi2007} noted, choosing $p$ at each step so that $pf$ and $f'$ share the same sign prevents cancellation when both terms are nonzero; a fixed $p>0$ gives no such protection. \citet{Kou2006} and Wu \cite{Wu2007} extended this weighting to systems, and \citet[Eqs.~(3)--(4)]{Ahmad2017} wrote the vector-weighted residual $e^{v\odot x}\odot F(x)$ and its matrix $J+\diag(v\odot F)$ explicitly. With unit weighting $v=\one$, the exponentially weighted iteration (EW) solves $(J+\diag F)h=F$ and updates $x$ to $x-h$. This method has been applied to multilinear systems \cite{Karimi2026}. Because local convergence to any zero of $F$ yields a small residual, identifying the computed root requires checking the endpoint directly.

Other solvers use M-tensor structure to stay positive. Ding and Wei \cite{DingWei2016} iterate an order-preserving fixed-point map, and Han \cite{Han2017} tracks a path of positive solutions from an identity tensor. \citet{LiXuGuan2021} take damped Newton steps in $y_i=x_i^{m-1}$ subject to $\cA x^{m-1}\ge\epsilon b$ for $0<\epsilon<1$, a condition violated by all sufficiently small starts at fixed $\epsilon$. He et al.\ \cite{HeLingQiZhou2018} and Bai et al.\ \cite{BaiHeLingZhou2021} use Newton-type iterations with line searches, the latter keeping iterates nonnegative; \citet{LiGuanXu2021} apply an inexact Newton method with a line search to the residual divided componentwise by $x^{[m-1]}$. Guo \cite{Guo2024} treats extremal nonnegative solutions when $b$ may have zero entries. Under $b>0$, the positive solution is unique and the competing roots of interest have negative components.

Without a positivity safeguard, root selection depends on both the parity of $m$ and the scale of the target. For a semi-symmetric strong M-tensor with positive solution $\one$, EW converges from every sufficiently small start to $-\one$ for odd $m$ and to $+\one$ for $m=4$ (Proposition~\ref{prop:mtensor}), and this selection persists in a neighborhood of $b$ (Section~\ref{sec:persist}). Along an invariant line, a specific target magnitude makes the second EW system inconsistent even though the first is invertible, and far from the roots iterates drift along the negative ray at unit rate (Section~\ref{sec:ray}, Proposition~\ref{prop:drift}). To separate the effect of sign from step length and acceptance criteria, Section~\ref{sec:correction} replaces the signed shift $F_i$ with a nonnegative one, producing a linearly implicit pseudo-transient step with componentwise pseudo-time increments \cite{MulderVanLeer1985,KelleyKeyes1998,CoffeyKelleyKeyes2003}. We use this shift strictly as a control rather than as a proposed globalization strategy or a globally convergent method. On 1,076 paired problems, switching from $F_i$ to $|F_i|$ alone raises the number of positive targets reached from 253 to 1,066, with a step guard supplying the remaining ten (Section~\ref{sec:causes}). In Section~\ref{sec:numerics}, paired experiments vary shift sign, length, acceptance rule, initialization and arithmetic precision independently alongside least-squares and continuation methods. \chg{Section~\ref{sec:causes} uses a first-order rounding model to separate floating-point effects from exact map behavior, tracks unresolved runs without an iterate cutoff and measures the role of the guard. Across 640 repeated Newton and EW runs, all 37 classification changes occurred among the 172 paths whose predicted relative rounding error reached one.}

\subsection*{Notation}
Throughout, $\|\cdot\|$ denotes the vector $\infty$-norm or its induced matrix norm unless a subscript indicates another norm. We interpret $|v|$, $\sgn(v)$ and inequalities between vectors or matrices componentwise. We write $\one=(1,\dots,1)^T$, denote the diagonal matrix with diagonal $v$ by $\diag(v)$, and use $u\odot v$ and $v^{[q]}$ for entrywise products and powers. A negative vector has strictly negative components; a nonpositive vector satisfies $v\le0$; a mixed-sign vector has at least one positive and one negative component. For a tensor $\cA=(a_{i_1\dots i_m})\in\R^{[m,n]}$, each index runs from $1$ to $n$, with vector and matrix contractions
\[
 (\cA x^{m-1})_i=\sum_{i_2,\ldots,i_m=1}^n a_{ii_2\ldots i_m}x_{i_2}\cdots x_{i_m},
 \qquad
 (\cA x^{m-2})_{ij}=\sum_{i_3,\ldots,i_m=1}^n a_{iji_3\ldots i_m}x_{i_3}\cdots x_{i_m}.
\]
\noindent The tensor $\cA$ is semi-symmetric if $a_{i_1i_2\dots i_m}$ is invariant under all permutations of $i_2,\dots,i_m$ \cite{DingWei2016}. We assume semi-symmetry whenever we write $J(x)=(m-1)\cA x^{m-2}$. The identity tensor $\cI$ has ones on its full diagonal and zeros elsewhere, so $\cI x^{m-1}=x^{[m-1]}$.

A Z-matrix (or Z-tensor) has nonpositive off-diagonal entries. A Z-matrix $M$ is a nonsingular M-matrix if and only if $Mv>0$ for some $v>0$, in which case $M^{-1}\ge0$ \cite{BermanPlemmons1994}. A tensor $\cA$ is a strong M-tensor if $\cA=s\cI-\cB$ with $\cB\ge0$ and $s>\rho(\cB)$, where $\rho(\cdot)$ is the spectral radius defined via $\cB v^{m-1}=\mu v^{[m-1]}$ for $v\in\mathbb C^n\setminus\{0\}$ and $\rho(\cB)=\max|\mu|$ \cite{NgQiZhou2009}. Equivalently, a Z-tensor is a strong M-tensor if $\cA v^{m-1}>0$ for some $v>0$ \cite{DingQiWei2013}. We use this test to verify the strong M-tensor property for the discrete boundary-value problem in Section~\ref{sec:bvp}.
\section{Sign and scale of an exponentially weighted shift}
\label{sec:analysis}

\begin{lemma}\label{lem:weight}
For $\lambda\neq0$, the weighted residual $\widehat F(x)=e^{\lambda\diag(x)}F(x)$ has the same zeros as $F$. Its Jacobian is
\[
  \widehat F'(x)=e^{\lambda\diag(x)}\bigl(J(x)+\lambda\diag(F(x))\bigr),
\]
and the Newton equation for $\widehat F$ is equivalent to
\begin{equation}\label{eq:ew}
  \bigl(J(x)+\lambda\diag(F(x))\bigr)s=-F(x),
\end{equation}
which defines a unique step if and only if the shifted matrix is nonsingular.
\end{lemma}
\begin{proof}
Differentiating row by row gives $\partial_j(e^{\lambda x_i}F_i)=e^{\lambda x_i}(\partial_jF_i+\lambda\delta_{ij}F_i)$. Because $e^{\lambda x_i}\ne0$, it preserves all zeros and cancels from each row of the Newton equation.
\end{proof}

EW solves \eqref{eq:ew} directly with diagonal shift $\lambda\diag(F(x_k))$, avoiding exponential evaluations; unless noted otherwise, $\lambda=1$. For $\lambda>0$, each shift entry has the sign of the corresponding residual component, and for $\lambda<0$ the signs flip. The shift can therefore be definite, semidefinite or indefinite depending on $F(x_k)$. Using a single scale $1/|\lambda|$ assumes commensurate components of $x$, and our numerical tests use dimensionless variables. More generally, any differentiable, invertible matrix function $D$ satisfies $(DF)'(x^\ast)=D(x^\ast)J(x^\ast)$ at a zero of $F$, preserving rank and local quadratic convergence at a simple root under the usual Lipschitz condition. Away from a root, however, $D$ can both remove and introduce singularities.

\begin{proposition}[Far-field steps]\label{prop:farfield}
Let $\lambda\in\R\setminus\{0\}$ and suppose $F_i(x)\ne0$ for every $i$. Set $D=\diag(F(x))$ and $\varepsilon=\|D^{-1}J(x)\|_\infty$. If $\varepsilon<|\lambda|$, the step in Lemma~\ref{lem:weight} exists uniquely and satisfies
\[
 \left\|s+\lambda^{-1}\one\right\|_\infty
 \le \frac{\varepsilon}{|\lambda|^2(1-\varepsilon/|\lambda|)}
 =\frac{\varepsilon}{|\lambda|(|\lambda|-\varepsilon)}.
\]
\end{proposition}
\begin{proof}
Let $E=\lambda^{-1}D^{-1}J$. The maximum absolute row sum gives $\|E\|_\infty=\varepsilon/|\lambda|<1$, so $\|(I+E)^{-1}\|_\infty\le(1-\|E\|_\infty)^{-1}$. Factoring $J+\lambda D=\lambda D(I+E)$ and using $D^{-1}F=\one$ gives
\[
 s=-\lambda^{-1}(I+E)^{-1}\one,\qquad
 s+\lambda^{-1}\one=\lambda^{-1}(I+E)^{-1}E\one .
\]
Since $\|\one\|_\infty=1$, the error norm is at most $|\lambda|^{-1}\|E\|_\infty/(1-\|E\|_\infty)$. The leading term has the sign of $-1/\lambda$ regardless of the sign of $\lambda$.
\end{proof}

In the far field (small $q=\varepsilon/|\lambda|$), the relative error in the leading step is at most $q/(1-q)$. If $\lambda>0$ and $q\le q_0<1/2$ throughout a forward-invariant region, every update decreases each component by at least $(1-2q_0)/[\lambda(1-q_0)]$; a small $q$ at a single point bounds only the next step, whereas sustained drift requires the bound along the orbit. If any component of $F$ vanishes, factoring through $D^{-1}$ fails even when the matrix in \eqref{eq:ew} is nonsingular. In \eqref{eq:mls}, each $F_i$ is a nonzero polynomial since $F_i(0)=-b_i<0$, so the union of their zero sets has measure zero, though a deterministic iterate can still land on it; for general smooth $F$, even the measure-zero property need not hold, and our sensitivity tests evaluate conditioning directly on the full coefficient matrix of each linear system. Moreover, decay of the weighted residual at infinity does not force the EW iterates to diverge. For $f(x)=x(2+\sin 2x)$, $e^xf(x)\to0$ as $x\to-\infty$, yet at $x=-(2j+1)\pi/2$ ($j=0,1,\ldots$) we have $f=2x$ and $f'+f=2$, so EW reaches zero in one step from arbitrarily far away. For the linear equation $f(x)=x-c$, the real basin boundary can be computed in closed form: substituting $z=\lambda(x-c)$ yields $z^+=z^2/(1+z)$, the Newton map for $ze^z$ studied in complex dynamics by Haruta \cite{Haruta1999}, and restricting to the real line isolates the effect of the denominator's sign.

\begin{proposition}[Linear equation]\label{prop:linear}
For $f(x)=x-c$ and $\lambda>0$, the error $e_k=x_k-c$ in Lemma~\ref{lem:weight} satisfies $e_{k+1}=\lambda e_k^2/(1+\lambda e_k)$. If $e_0>-1/\lambda$ and $e_0\ne0$, then $e_k\to0$ quadratically. If $e_0<-1/\lambda$, then $(e_k)$ decreases to $-\infty$ with $e_{k+1}-e_k\to-1/\lambda$. At $e_0=-1/\lambda$, division by zero leaves the iteration undefined.
\end{proposition}
\begin{proof}
If $1+\lambda e_0>0$, then $e_1\ge0$, and $0<e_{k+1}<\min(e_k,\lambda e_k^2)$ whenever $e_k>0$. The nonnegative tail converges to the sole fixed point $0$, with $e_{k+1}/e_k^2\to\lambda$ for $e_0\ne0$. If $1+\lambda e_k<0$, then $e_{k+1}-e_k=-e_k/(1+\lambda e_k)<0$, so $1+\lambda e_{k+1}<0$ persists. Any finite limit would have to be the fixed point $0$, which a decreasing negative sequence cannot reach. As $e_k\to-\infty$, the increment approaches $-1/\lambda$.
\end{proof}

\Needspace{278pt}
For $\lambda=1$, the basin of $x-c$ is the open half-line $(c-1,\infty)$, whereas ordinary Newton reaches $c$ in one step from any start. With $c=2$, Figure~\ref{fig:mechanism} compares the two shifted maps from a common start and shows the critical point at $x=1$ created by weighting. From $x_0=0.5$, the first EW tangent hits the axis at $x_1=-2.5$ (an increment of $-3$), and subsequent increments approach $-1$.
\Fig{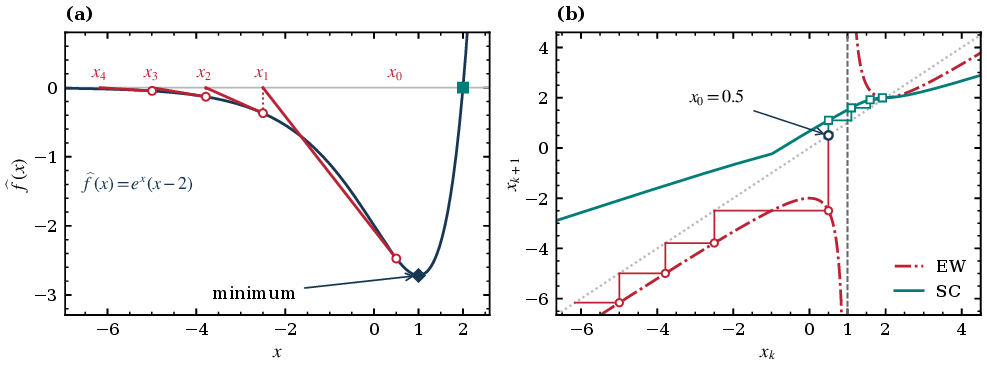}{(a) Tangents to the exponentially weighted residual. (b) EW and sign-consistent (SC) maps of Sections~\ref{sec:analysis} and~\ref{sec:correction} with $\lambda=\beta_0=\ell_0=1$. The vertical dashed line marks the EW pole.}{fig:mechanism}

\FloatBarrier
\subsection{Selection of the root near the origin}
When $x^\ast=\one$, the parity of $m$ determines whether $F(-\one)$ equals $0$ or $-2b$. Near the origin, the first EW iterate approaches $-\one$ as the starting scale vanishes. Convergence of the full orbit is a separate limit, taken at a fixed positive starting scale.

\begin{proposition}[M-tensor systems]\label{prop:mtensor}
Fix a semi-symmetric strong M-tensor $\cA$ of order $m\ge3$, a right-hand side $b>0$ and a direction $w>0$. Write $d=m-1$, $F_b(x)=\cA x^d-b$ and $J=F_b'$. For EW with $\lambda=1$ and $x_0=\tau w$, the first step exists for all sufficiently small $\tau>0$, and as $\tau\downarrow0$,
\[
 J(x_0)+\diag(F_b(x_0))\longrightarrow-\diag(b),\qquad x_1\longrightarrow-\one.
\]
Suppose also that $b=\cA\one^d$. For even $m\ge4$, the second step exists for all sufficiently small $\tau>0$ and satisfies, as $\tau\downarrow0$,
\[
 s_1\longrightarrow\tfrac{2}{m-3}\one,\qquad
 x_2\longrightarrow\Bigl(\tfrac{2}{m-3}-1\Bigr)\one .
\]
For odd $m$ or $m=4$, there exists $\tau_\ast>0$ such that for every fixed $0<\tau<\tau_\ast$ the entire orbit is defined and
\[
 \lim_{k\to\infty}x_k=
 \begin{cases}
 -\one & \text{if $m$ is odd},\\
 \phantom{-}\one & \text{if $m=4$}.
 \end{cases}
\]
For even $m\ge6$, the second-iterate limit alone does not determine the behavior of the orbit.
\end{proposition}
\begin{proof}
With $F=F_b$, homogeneity gives $F(x_0)=-b+O(\tau^d)$ and $J(x_0)=O(\tau^{d-1})$. Because $-\diag(b)$ is nonsingular, $s_0=-\one+O(\tau^{d-1})$ and $x_1=-\one+O(\tau)$. These bounds are uniform for $w$ in a bounded set and $b$ in a compact subset of the positive orthant, where $\|\diag(b)^{-1}\|_\infty=1/\min_i b_i$ stays bounded.

At $\one$, the Z-matrix $J(\one)$ satisfies $J(\one)\one=(m-1)b>0$, so it is a nonsingular M-matrix. For odd $m$, $\cA(-\one)^{m-1}=\cA\one^{m-1}=b$ gives $F(-\one)=0$ and $J(-\one)=-J(\one)$ nonsingular. The weighted Newton map is locally attractive at $-\one$, so $x_1$ falls in its basin for every sufficiently small $\tau>0$.

For even $m$, $\cA(-\one)^{m-1}=-\cA\one^{m-1}=-b$, giving $F(-\one)=-2b$ and $J(-\one)=(m-1)\cA\one^{m-2}$. The limiting second matrix
\[
 M=(m-1)\cA\one^{m-2}-2\diag(b)
\]
\noindent is a Z-matrix because a diagonal shift preserves off-diagonal signs. Since $(\cA\one^{m-2})\one=b$, we have $M\one=(m-3)b>0$, so $M$ is a nonsingular M-matrix with no further spectral assumption. Continuity of matrix inversion gives $s_1\to 2M^{-1}b=2\one/(m-3)$, yielding the stated limit for $x_2$. For $m=4$, this places $x_2$ inside the local basin of $\one$ for sufficiently small $\tau$.
\end{proof}

The first-step limit requires $m\ge3$ so that $J(\tau w)\to0$; for $m=2$, $F(x)=x-1$ with $x_0=\tau$ gives $x_1=\tau+(1-\tau)/\tau$ instead. At $m=6$, $x_2\to-\one/3$, which leaves the limit as $k\to\infty$ open (Section~\ref{sec:traj} gives a convergent example). Uniformity of the first-iterate limit can also fail if $b$ approaches the boundary of the positive orthant: for $F_b(x)=x^2-b$ with $x_0=\tau$ and $b=\tau$, we get $x_1=\tau+(1-\tau)/(1+\tau)\to1$, even though $x_1\to-1$ for every fixed $b>0$. \phantomsection\label{sec:persist}For a fixed tensor, however, the root selection of Proposition~\ref{prop:mtensor} persists under small perturbations of $b$. Take $\cA$ as in Proposition~\ref{prop:mtensor} with $b_\circ=\cA\one^d>0$ and $\lambda=1$, and set $(p,z)=(1,-\one)$ for odd $m$ and $(p,z)=(2,\one)$ for $m=4$. Then there exist $\rho>0$ and $0<\delta<\min_i(b_\circ)_i$ such that whenever
\[
 \|x_0\|_\infty<\rho,\qquad \|b-b_\circ\|_\infty<\delta ,
\]
the EW iterates converge uniformly over these pairs to $z_b=-x^\ast(b)$ for odd $m$ and $z_b=x^\ast(b)$ for $m=4$, where $x^\ast(b)$ is the unique positive solution for $b$. For $x_0=\tau w$, the same threshold $0<\tau<\rho/\|w\|_\infty$ holds across all $b$ in this neighborhood.

\begin{proof}
For the EW map $G_b$, the first $p$ systems at $(0,b_\circ)$ are nonsingular and $G_{b_\circ}^{p}(0)=z$. Since $z$ is a simple root, $G_{b_\circ}(z)=z$ and $D_xG_{b_\circ}(z)=0$. By smoothness near $(z,b_\circ)$, pick a closed infinity-norm ball $B$ around $z$ of radius $0<r<1$ and a neighborhood of $b_\circ$ small enough that $\|D_xG_b\|_\infty\le1/2$ on their product. Shrinking the neighborhood of $b_\circ$ so that $\|G_b(z)-z\|_\infty\le r/2$ makes each $G_b$ a contraction on $B$. Continuity of the first $p$ solves then yields $\rho$ and $\delta$ such that $x_p\in B$ for all stated pairs.

The unique fixed point in $B$ satisfies $F_b=0$ and shares the component signs of $z$. For odd $m$, $d=m-1$ is even and $\cA(-u)^d=\cA u^d$, so negating this negative fixed point gives the unique positive solution; for $m=4$, the fixed point is already positive. In both cases,
\[
 \|x_{p+j}-z_b\|_\infty\le 2^{-j}\|x_p-z_b\|_\infty
 \le 2r\,2^{-j},\qquad j\ge0 .\qedhere
\]
\end{proof}
Convergence as $k\to\infty$ is uniform over the stated pairs even though $z_b$ varies with $b$. Because $\rho$ and $\delta$ may depend on $\cA$, this bound does not extend uniformly across tensors or dimensions.

\subsection{An invariant line and a pole in the second solve}\label{sec:ray}
Target magnitude affects solvability of the second step even on an invariant line. With $d=m-1$, assume $r=\cA\one^d>0$ and set $b=c^dr$ for $c>0$. Along $x=t\one$, homogeneity gives $F=(t^d-c^d)r$ and $J\one=dt^{d-1}r$. Whenever the full shifted matrix is nonsingular, a signed shift $\diag(F)/\ell(t)$ with a common positive length $\ell(t)$ produces
\begin{equation}\label{eq:ray}
 t^+=t-\frac{t^d-c^d}{dt^{d-1}+(t^d-c^d)/\ell(t)} .
\end{equation}
Direct substitution confirms that $(t^+-t)\one$ is the unique step; a zero denominator puts $\one$ in the null space, whereas a nonzero denominator does not by itself guarantee invertibility in transverse directions. With $\ell(t)=1$, starting at $t_0=0$ gives $t_1=-1$, and for even $m$ the second denominator is $d-1-c^d$. At $c=(d-1)^{1/d}$, the second matrix $M_c$ is a Z-matrix with zero row sums, making the system inconsistent: if $s_i$ is a minimum component of a candidate step, then $(M_cs)_i=\sum_{j\ne i}(M_c)_{ij}(s_j-s_i)\le0$, contradicting the required right-hand side $dr_i>0$. Below this threshold, $M_c\one>0$, so the second step exists uniquely and $t_2=-1+(1+c^d)/(d-1-c^d)\to+\infty$ as $c\uparrow(d-1)^{1/d}$; at $m=4$ and $c=1$, $t_2$ lands directly on the target. For $m=4$, $c=5$ and $t=-a\le0$, the unit-length denominator satisfies $3a^2-a^3-125\le4-125<0$, so every defined step decreases $t$ by at least one. With $\ell(t)=\max(1,|t|)$ and $a\ge1$, the denominator becomes $2a^2-125/a$ and changes sign at $a=(125/2)^{1/3}$, allowing the signed step to reverse direction on a uniform state with unit shift multiplier. Section~\ref{sec:factorial} tests this behavior with nonuniform perturbations and step rejections.

\begin{added}
Far down the negative ray, the far-field bound of Proposition~\ref{prop:farfield} holds along the entire orbit. The next result allows nonuniform starts and general $b$.

\begin{proposition}[Drift along the negative ray]\label{prop:drift}
Let $\cA$ be semi-symmetric of order $m\ge3$ with $d=m-1$ and $r=\cA\one^d\ge\mu\one$ for some $\mu>0$, and let $b\in\R^n$. Set $\sigma=\max_i\sum_{i_2,\ldots,i_m}|a_{ii_2\ldots i_m}|$ and choose $\theta\in(0,1)$ with $\nu=\mu-\sigma\bigl((1+\theta)^d-1\bigr)>0$. There exists $a_\ast>0$ such that whenever $a_0\ge a_\ast$ and $\|x_0+a_0\one\|_\infty\le\theta a_0$, the EW orbit with $\lambda=1$ is defined for all $k$ and satisfies
\[
 \|x_k+(a_0+k)\one\|_\infty\le\theta(a_0+k),\qquad
 \|s_k+\one\|_\infty\le\frac{2C}{a_0+k},\qquad
 C=\frac{2d\sigma(1+\theta)^{d-1}}{\nu}.
\]
Every component of $x_k$ therefore tends to $-\infty$. One may take $a_\ast=\max\{2C/\theta,(2\|b\|_\infty/\nu)^{1/d}\}$.
\end{proposition}
\begin{proof}
Suppose $\|x+a\one\|_\infty\le\theta a$ with $a\ge a_\ast$ and set $y=-x$. Any product of $d$ components of $y$ differs from $a^d$ by at most $a^d((1+\theta)^d-1)$, so $(\cA y^d)_i\ge\nu a^d$. Since $\cA x^d=(-1)^d\cA y^d$ and $\nu a^d\ge2\|b\|_\infty$, we get $|F_i(x)|\ge\nu a^d/2$ for all $i$. The absolute row sums of $J(x)$ are at most $d\sigma(1+\theta)^{d-1}a^{d-1}$. Hence $\varepsilon$ in Proposition~\ref{prop:farfield} is at most $C/a\le\theta/2<1/2$, giving a unique step with $\|s+\one\|_\infty\le\varepsilon/(1-\varepsilon)\le2C/a\le\theta$. Thus
\[
 \|x+s+(a+1)\one\|_\infty\le\|x+a\one\|_\infty+\|s+\one\|_\infty\le\theta(a+1),
\]
and induction on $k$ completes the proof.
\end{proof}

These hypotheses hold for any order $m\ge3$ and any sign pattern of $b$. Once an orbit enters this cone, it cannot return to a root, regardless of the update budget. The constants are conservative when the row sums of $\cB$ approach the diagonal coefficient and $\mu$ is small.
\end{added}
\section{A sign-consistent shift}
\label{sec:correction}

A nonnegative diagonal shift depends on how equations are oriented and paired with variables. We pair row $i$ with $x_i$ using the orientation in \eqref{eq:mls}, where the coefficient $a_{i\ldots i}$ of $x_i^d$ stays positive even if iterates leave the positive orthant. Its derivative is positive for $x_i>0$, though off-diagonal terms can still make $J_{ii}$ negative there; for instance, an interior row of the boundary-value problem in Section~\ref{sec:bvp} has $J_{ii}=6x_i^2-2x_i(x_{i-1}+x_{i+1})$. Because reversing an equation alters the shift, the row pairing and orientation are part of the method's definition.

\begin{definition}[SC step]\label{def:sc}
For $\beta_k>0$ and $\ell_0>0$, define $\ell_{k,i}=\max(\ell_0,|x_{k,i}|)$. The sign-consistent (SC) step and update are
\begin{equation}\label{eq:sc}
  \bigl(J(x_k)+\beta_k\,\diag(|F_i(x_k)|/\ell_{k,i})\bigr)s_k=-F(x_k),\qquad x_{k+1}=x_k+s_k .
\end{equation}
\end{definition}

For bounded $\beta_k$, this nonnegative shift vanishes at a root. Its diagonal entries act as inverse pseudo-time increments $\Delta\tau_i^{-1}=\beta_k|F_i(x_k)|/\ell_{k,i}$ \cite{MulderVanLeer1985,KelleyKeyes1998}, vanishing when $F_i=0$ (no finite time increment in that row). In one dimension, \eqref{eq:sc} has Wu's form \cite{Wu2000} with $p_k=\beta_k\sgn(f(x_k))/\ell_k$ held constant during the solve; differentiating $e^{xp(x)}f(x)$ instead would add $xp'(x)f(x)$ to the denominator wherever $p$ is differentiable.

\begin{proposition}\label{prop:sc}
\begin{enumerate}
\item[(i)] If $J(x_k)$ is a nonsingular M-matrix, then so is the matrix in \eqref{eq:sc}, with $0\le(J+\beta_kW_k)^{-1}\le J^{-1}$ for $W_k=\diag(|F_i(x_k)|/\ell_{k,i})$. If in addition $F(x_k)\le0$, then $s_k\ge0$.
\item[(ii)] If $F_i(x_k)\ne0$ for all $i$ and $\varepsilon_\ell=\|W_k^{-1}J(x_k)\|_\infty<\beta_k$, the step exists uniquely and satisfies
\[
 \left\|s_k+\beta_k^{-1}\bigl(\ell_k\odot\sgn(F(x_k))\bigr)\right\|_\infty
 \le \frac{\varepsilon_\ell\|\ell_k\|_\infty}{\beta_k^2(1-\varepsilon_\ell/\beta_k)}
 =\frac{\varepsilon_\ell\|\ell_k\|_\infty}{\beta_k(\beta_k-\varepsilon_\ell)}.
\]
\item[(iii)] If $J$ is Lipschitz continuous near a simple root $x^\ast$ and $\beta_k\le\bar\beta$, then \eqref{eq:sc} converges at least quadratically from all $x_0$ sufficiently close to $x^\ast$.
\end{enumerate}
\end{proposition}
\begin{proof}
(i) By the M-matrix hypothesis, $Jv>0$ for some $v>0$. Then the Z-matrix $H=J+\beta_kW_k$ satisfies $Hv\ge Jv>0$, so $H$ is a nonsingular M-matrix with $H^{-1}\ge0$ and
\[
 J^{-1}-H^{-1}=J^{-1}\beta_kW_kH^{-1}\ge0 .
\]
When $F(x_k)\le0$, nonnegativity of $H^{-1}$ gives $s_k=-H^{-1}F(x_k)\ge0$.

(ii) Set $v_k=W_k^{-1}F(x_k)=\ell_k\odot\sgn(F(x_k))$ and $E_k=\beta_k^{-1}W_k^{-1}J(x_k)$. Because all residual components are nonzero, $\|v_k\|_\infty=\|\ell_k\|_\infty$. Factoring $H=\beta_kW_k(I+E_k)$ gives
\[
 s_k+\beta_k^{-1}v_k=\beta_k^{-1}(I+E_k)^{-1}E_kv_k .
\]
Applying the norm bound from Proposition~\ref{prop:farfield} with $\|E_k\|_\infty=\varepsilon_\ell/\beta_k<1$ yields the estimate, with one factor of $\beta_k^{-1}$ from the step and one from $E_k$.

(iii) Let $e=x_k-x^\ast$ and $e^+=x_{k+1}-x^\ast$. Since $\|\beta_kW_k\|\le\bar\beta\|F(x_k)\|/\ell_0=O(\|e\|)$, $H^{-1}$ exists and stays uniformly bounded near $x^\ast$. Writing
\[
 e^+=H^{-1}\bigl(Je-F(x_k)+\beta_kW_ke\bigr),
\]
both $\|Je-F(x_k)\|$ and $\|\beta_kW_ke\|$ are $O(\|e\|^2)$ by Lipschitz continuity, giving $\|e^+\|\le C_{\bar\beta}\|e\|^2$. Thus a sufficiently small ball maps into itself without differentiating the absolute value or the maximum.\qedhere
\end{proof}

For \eqref{eq:mls} with a semi-symmetric Z-tensor, $J(x)$ is a Z-matrix for $x\ge0$ and satisfies $J(x)x=(m-1)\cA x^{m-1}$, so $J(x)$ is a nonsingular M-matrix whenever $x>0$ and $\cA x^{m-1}>0$. Part~(i) then yields $s_k\ge0$ when $F\le0$, though the next iterate need not preserve $F\le0$: for $F=x^2-1/4$ with $x=0.01$ and $\ell=\beta=1$, the update $0.01+0.2499/0.2699\approx0.936$ overshoots $1/2$ while still passing the factor-ten residual test below, so monotonicity of the whole sequence requires stronger hypotheses. Independently of the M-matrix assumption, part~(ii) guarantees that every step component has the sign of the leading term when
\[
 \frac{\varepsilon_\ell\|\ell_k\|}{\beta_k-\varepsilon_\ell}<\min_i\ell_{k,i},
\]
and at fixed $x$ with invertible $W$, the step expands as $s=-\beta^{-1}W^{-1}F+O(\beta^{-2})$ as $\beta\to\infty$. Under Proposition~\ref{prop:mtensor} with $x_0=\tau w$, letting $\tau\downarrow0$ gives $J\to0$ and $|F|\to b$. For $\ell_0=\beta_0=1$, the first SC trial approaches $+\one$, whereas the first EW iterate approaches $-\one$; whether SC accepts that trial depends on the guard below.

\subsection{Acceptance and local behavior}\label{sec:guard}
Starting from $\beta_0=\ell_0=1$, the default guard rejects a failed linear solve, a nonfinite trial residual, or a residual ratio $q_k=\|F(x_k+s_k)\|_2/\|F(x_k)\|_2$ exceeding $g=10$. On rejection, the trial weight multiplies by four and the step is recomputed using the same $x_k$ and $J$. At most 30 weight increases are allowed per iterate; rejection 31 stops the run. Writing $\beta_k^{(0)}$ for the first trial weight at $x_k$ and $\beta_k^{\mathrm{acc}}$ for the accepted weight, we set $\beta_0^{(0)}=\beta_0$ and
\begin{equation}\label{eq:down}
  \beta_{k+1}^{(0)}=\max\bigl(\beta_0,\beta_k^{\mathrm{acc}}\min(1,\|F(x_{k+1})\|_2/\|F(x_k)\|_2)\bigr).
\end{equation}
This rule caps residual growth while still allowing nonmonotone steps. To isolate individual choices, we also test signed numerators $F_i$, fixed lengths $\ell_{k,i}=\ell_0$ and unguarded runs with $\beta_k=1$. A signed numerator, fixed unit length and no guard recover EW.

Near a simple root, the first SC trial is accepted whenever the initial weight lies in a fixed bounded interval. Fix $B\ge\beta_0$ before selecting the neighborhood so that Proposition~\ref{prop:sc}(iii) holds uniformly on $[\beta_0,B]$. Local equivalence of residual and error norms gives $q_k\le C'_B\|e\|$ away from $x^\ast$ inside that neighborhood. Pick a ball of radius $r(B)$ within it such that $C_Br(B)<1$ and $C'_Br(B)<1$. From any point in the ball with $\beta_k^{(0)}\in[\beta_0,B]$, the first trial remains in the ball, passes the guard and yields $\beta_{k+1}^{(0)}\le\beta_k^{(0)}$. Induction gives local acceptance and quadratic convergence, though the retry cap by itself does not bound weights along an arbitrary sequence of accepted steps.

\subsection{How rescaling changes the iteration}\label{sec:scaling}
The effect of the length floor depends on the solution scale. For $c>0$ and fixed $\bstar>0$, let $F_c(x)=\cA x^d-c^d\bstar$. Setting $x_k=cy_k$ and $s_k=c\,\Delta y_k$ gives
\begin{equation}\label{eq:scale}
 F_c(cy)=c^dF_1(y),\qquad J_c(cy)=c^{d-1}J_1(y).
\end{equation}
Dividing the step equations by $c^d$ replaces the EW parameter $\lambda$ by $c\lambda$. For SC, the normalized floor is $L_{\min}=\ell_0/c$, the effective length is $L_{k,i}=\ell_{k,i}/c=\max\{L_{\min},|y_{k,i}|\}$, and the step equation becomes
\[
 \left[J_1(y_k)+\beta_k\diag\!\left(\frac{|F_{1,i}(y_k)|}{L_{k,i}}\right)\right]\Delta y_k=-F_1(y_k).
\]
Keeping $x_0$ and $\ell_0$ fixed makes both $y_0=x_0/c$ and $L_{\min}=\ell_0/c$ vary with $c$. To hold the normalized start at $\xi$, set $x_0(c)=c\xi$. In EW, pairing this with $\lambda(c)=\lambda_{\rm ref}/c$ preserves the normalized parameter. In SC, setting $\ell_0(c)=cL_{\rm ref}$ for fixed $L_{\rm ref}>0$ while keeping $\beta_0$ and $g$ fixed causes $c^d$ to cancel in every defined residual ratio by \eqref{eq:scale}, yielding identical acceptance decisions and weight updates. With a common relative tolerance and an iterate cutoff proportional to $c$, the normalized paths coincide in exact arithmetic while the steps exist. If $F_c(x_0)=0$, the run stops immediately before forming any ratio.

The same homogeneity holds for the Ding--Wei (DW) fixed-point map \cite{DingWei2016}. For $\cA=\eta\cI-\cB$ with $\cB\ge0$ and $\eta>\rho(\cB)$,
\begin{equation}\label{eq:dw}
 T_c(x)=\left(\frac{\cB x^d+c^d\bstar}{\eta}\right)^{[1/d]},
 \qquad T_c(cy)=cT_1(y).
\end{equation}
Because $T_c$ is order-preserving on nonnegative vectors, any start $x_0\ge0$ with $x_0\le T_c(x_0)$ produces a nondecreasing sequence bounded above by any sufficiently large multiple of $x^\ast$, which therefore converges to $x^\ast$. We check the initial inequality whenever we invoke monotonicity.
\section{Numerical results}\label{sec:numerics}

Convergence is judged by the unweighted residual, and the final iterate identifies the root. If $x_0$ is an exact root, the run terminates without an update or residual ratio. For $\|F(x_0)\|_2>0$, the stopping test for systems and the relative target error are
\begin{equation}\label{eq:criteria}
 \Rrel(k)=\frac{\|F(x_k)\|_2}{\|F(x_0)\|_2}\le10^{-10},
 \qquad \err(k)=\frac{\|x_k-x^\ast\|_\infty}{\|x^\ast\|_\infty}.
\end{equation}
Stopping does not depend on $\err$. A target hit requires both a residual pass and $\err$ below the prescribed tolerance. Other residual passes are classified by their smallest and largest signed components and their distance to $-x^\ast$. Runs that fail the residual test are grouped by cause: failed linear solve, line-search exhaustion, rejection limit, nonfinite value, iterate cutoff or update budget. Hitting a finite cutoff or budget does not prove divergence. \chg{Section~\ref{sec:causes} repeats the unresolved Newton and EW runs from the dense and magnitude studies with a larger budget and no cutoff. Classification of residual passes is insensitive to the error tolerance: across the dense, magnitude, refinement, initialization, sparse and rescaling studies, all 5,050 target hits had $\err<2.9\times10^{-10}$ and all 1,710 other residual passes had $\err>1.10$, so any threshold in between yields identical counts.}

Matching the archived runs, scalar problems require $|f|\le10^{-12}$ and absolute error below $10^{-8}$ within 200 accepted updates; the boundary-value problem uses $\Rrel$ and absolute maximum error below $10^{-8}$ within 1,000 updates; the dense comparisons and factorial study require $\err<10^{-6}$ within 500 and 300 updates, respectively; individual tensor trajectories use 60 updates and $\err<10^{-8}$; and the magnitude and rescaling studies use $\err<10^{-8}$ with 200 Newton-type updates or 20,000 DW updates. Unless stated otherwise, Newton-type runs stop if an accepted iterate satisfies $\|x_k\|_\infty>10^8$. The quintic, discrete boundary equations, and dense sine and random tensor families follow \cite{Karimi2026}. Methods are paired on identical instances, with tensors normalized as in Section~\ref{sec:dense}. Unless noted otherwise, runs use binary64 arithmetic in Python 3.12.16, NumPy 2.3.5, SciPy 1.17.0 \cite{Harris2020,Virtanen2020} and single-threaded OpenBLAS 0.3.30. Linear solves use NumPy for dense systems and sparse LU for the boundary-value problem and larger sparse systems, and each seed initializes its own NumPy \texttt{default\_rng} instance.

Newton and EW take full steps. Newton--LS (LS) backtracks along the Newton step $s$ for $\|F\|_2^2/2$ \cite{NocedalWright2006}, halving $t$ from $1$ until
\[
 \|F(x+ts)\|_2^2\le (1-2\cdot10^{-4}t)\|F(x)\|_2^2,
\]
and stops if the next trial length would fall below $10^{-8}$. Scalar-shift pseudo-transient continuation (PTC) solves $(J+\sigma I)s=-F$ with $\sigma_0=\|F(x_0)\|_\infty$ under the SC acceptance rule, multiplying $\sigma$ by four on rejection and by $q_k$ on acceptance with no lower bound. We track linear solves and residual evaluations separately because retries add linear solves whereas backtracking adds residual evaluations.

\subsection{Scalar, boundary-value and dense tensor benchmarks}\label{sec:scalar}
The scalar grid $x_0=-6+0.05j$ ($j=0,\ldots,240$) straddles the EW basin boundary for $x-2$ and includes the pole. Of the 241 starts, 100 lie in the basin of Proposition~\ref{prop:linear}, $x_0=1$ fails the linear solve, and all 140 starts below $1$ exhaust the update budget. For $f(x)=\arctan x$, ordinary Newton's real basin is bounded by a two-cycle. The map $G(x)=x-(1+x^2)\arctan x$ is odd and negative for $x>0$ since $G(0)=0$ and $G'(x)=-2x\arctan x<0$. Its two-cycle is $\{-a,a\}$, where
\[
 (1+a^2)\arctan a=2a,\qquad a\approx1.39174520027.
\]
Here $h(x)=(1+x^2)\arctan x-2x$ vanishes at $0$, grows without bound as $x\to\infty$, and has derivative $2x\arctan x-1$ increasing strictly from $-1$ to $\infty$ on $(0,\infty)$, giving a unique positive zero. Because $|G(x)|-x=h(x)$ for $x>0$, magnitudes decay to $0$ inside $(-a,a)$ and diverge outside it.

\begin{figure}[t]\centering
\includegraphics[width=\linewidth]{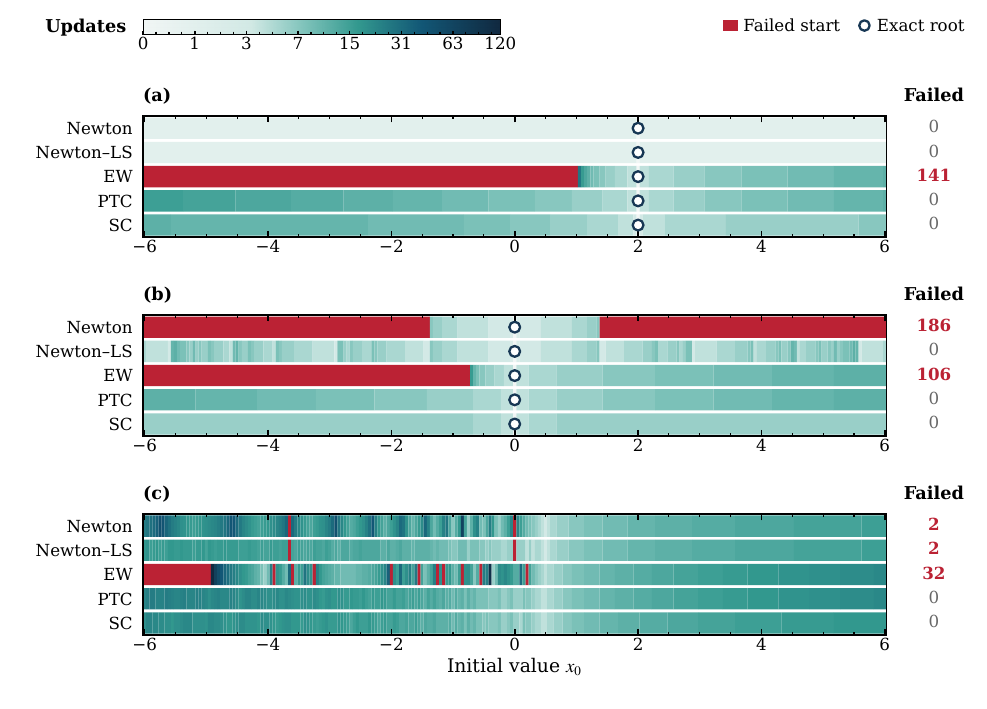}
\caption{Updates from the scalar grid for (a) $x-2$, (b) $\arctan x$ and (c) $10x^5+6x^3-1$. Shading represents $\log(1+k)$, open circles denote exact starting roots and red marks denote unsuccessful starts. For Newton, LS, EW, PTC and SC, respectively, failure counts are $(0,0,141,0,0)$ in (a), $(186,0,106,0,0)$ in (b) and $(2,2,32,0,0)$ in (c).}\label{fig:scalar}\end{figure}

On this grid for $\arctan x$, Newton converged from 55 starts and hit the iterate cutoff from 186. EW exhausted the budget on the 106 starts at or below $-0.75$. LS, PTC and SC passed all 241 starts, averaging 5.30, 8.13 and 5.83 updates, respectively. For $10x^5+6x^3-1$, we used the same grid and bracketed the unique real root on $[0,1]$. Both Newton and LS encounter $f'(0)=0$; from $-3.65$, full Newton hit the iterate cutoff and LS exhausted its step floor. EW hit the update budget on 32 starts, whereas PTC and SC passed all 241 starts in averages of 15.32 and 13.98 updates. Figure~\ref{fig:scalar} shows all sampled starts, marking exact starting roots and failed runs.

\phantomsection\label{sec:bvp}
For the discrete boundary-value problem $-u^2u''=1$ on $(0,1)$ with unit boundary values, we discretize on $n$ nodes with spacing $h=1/(n-1)$ and $z_i=(i-1)h$:
\begin{equation}\label{eq:bvp}
 2x_i^3-x_i^2(x_{i-1}+x_{i+1})=h^2
 \quad(2\le i\le n-1),\qquad x_1^3=x_n^3=1 .
\end{equation}
Symmetrizing the trailing indices as in \citet{DingWei2016} yields a Z-tensor. At $v_i=1+z_i(1-z_i)$, contraction gives $2v_i^2h^2>0$ at interior nodes and $1$ at both boundaries, so the positivity criterion of \citet{DingQiWei2013} confirms a strong M-tensor. At $x_0=\tau\one$ ($\tau>0$), homogeneity gives $J(x_0)=\tau^2J(\one)$, preserving the condition number at fixed $n$ while scaling $\|J(x_0)^{-1}\|$ by $\tau^{-2}$. The first Newton step is
\[
 s_i=\tau^{-2}\left(\frac{1-\tau^3}{3}+\frac{z_i(1-z_i)}{2}\right).
\]
At $\tau=10^{-4}$, $\max_i s_i$ approaches $4.58\times10^7$ as $n$ grows, and the two boundary rows contribute $\sqrt{2}/(27\tau^6)\approx5.24\times10^{22}$ to $\|F(x_1)\|_2$. The large transient comes directly from the inverse scaling at $x_0$.

\Needspace{319pt}
To evaluate the nonlinear solve separately from discretization error, we computed an 80-digit reference solution on each grid by shooting: starting from $y_1=1$ and $y_2=q$, we marched $y_{i+1}=2y_i-y_{i-1}-h^2/y_i^2$ and ran 240 bisections on $[1,1+h]$ to satisfy $y_n=1$. All five reference vectors were positive with maximum absolute discrete residual below $1.1\times10^{-72}$. The earlier double-precision Newton reference from $\one$ hit its 50-update limit for $n=40,80,160$, yet agreed with the shooting reference to within $1.64\times10^{-13}$ in maximum norm. All four methods in Table~\ref{tab:kg} reached the positive target on every grid and reproduced all 20 archived update counts. At $n=40$, LS and SC both took five accepted updates, but LS used 31 residual evaluations against six for SC. PTC took 40, 61 and 295 updates on the first three grids and exhausted 1,000 updates on the last two without passing the residual test.
\begin{table}[H]\centering
\caption{Discrete boundary-value problem from $10^{-4}\,\one$. Each pair gives accepted updates and residual evaluations, including the initial evaluation. The last column gives the largest absolute error in the infinity norm across the four methods.}\label{tab:kg}
\begingroup\small\setlength{\tabcolsep}{4pt}\renewcommand{\arraystretch}{1.06}
\begin{tabular*}{\linewidth}{@{\extracolsep{\fill}}rccccr@{}}
\toprule
$n$ & Newton & Newton--LS & EW & SC & Max.\ abs.\ error \\
\midrule
10 & $49/50$ & $6/32$ & $7/8$ & $5/6$ & $5.67\times10^{-11}$ \\
20 & $49/50$ & $6/32$ & $7/8$ & $5/6$ & $5.30\times10^{-11}$ \\
40 & $48/49$ & $5/31$ & $7/8$ & $5/6$ & $1.65\times10^{-9}$ \\
80 & $48/49$ & $5/31$ & $7/8$ & $5/6$ & $1.64\times10^{-9}$ \\
160 & $48/49$ & $5/31$ & $7/8$ & $5/6$ & $1.64\times10^{-9}$ \\
\bottomrule
\end{tabular*}
\endgroup\end{table}
\FloatBarrier

\phantomsection\label{sec:dense}
In the dense tests, we normalize the tensor so that $b>0$ at $x^\ast=\one$. The sine family uses $|\sin(i_1+\cdots+i_m)|$ with one-based indices in radians; the random family averages independent uniform $[0,1)$ entries over all $m!$ mode permutations. Dividing by the maximum row sum gives $\cB$ with $\rho(\cB)\le\max_i(\cB\one^d)_i=1$, making $\cA=1.01\cI-\cB$ a strong M-tensor. Uniform targets use $x^\ast=c\one$ and $b=\cA(c\one)^d$. Nonuniform targets use $b=a^d(\one+u)$ with $u_i\sim U[0,1)$, so $x^\ast(a)=ax^\ast(1)$. At $a=1$, the order-four sine case in Table~\ref{tab:replication} has $\|x^\ast\|_\infty\approx5.281$, showing that target magnitude depends on the specific tensor and right-hand side as well as $m$ and $n$.

Without normalization, $\eta=\rho(\cB)+1$ still produces a strong M-tensor $\eta\cI-\cB$, but $b=\cA\one^d$ is strictly positive only when every row sum of $\cB$ is below $\eta$. For example, with $n=2$ and $\cB_{1,2,\ldots,2}=2$ as the sole nonzero entry, any nonzero eigenvalue forces $x_2=0$ and then $x_1=0$, so $\rho(\cB)=0$. Setting $\eta=1$ gives $b=(-1,1)^T$, yet $x_2^d=1$ and $x_1^d=2x_2^d-1$ still have the unique positive solution $(1,1)^T$. Positivity of $b$ is therefore sufficient for uniqueness here, not necessary. On the four unnormalized arrays behind Table~\ref{tab:replication}, the estimated minima of $(\rho+1)\one-\cB\one^d$ are about $-1.55$, $-52.49$, $-8.34$ and $-41.23$ in table order.

Nonuniform reference solutions were computed by iterating \eqref{eq:dw} from $0$ until $\|x_{k+1}-x_k\|_\infty\le10^{-12}\|x_{k+1}\|_\infty$ or 100,000 updates, followed by five Newton steps. In method comparisons, DW instead starts from the same positive $x_0$ as the other methods, uses its own update budget and takes no Newton steps. For any positive vector $v$, the componentwise residual error
\[
 \delta_v=\max_i\left|\frac{(\cA v^d)_i}{b_i}-1\right|
\]
encloses $x^\ast$ whenever $\delta_v<1$:
\[
 (1+\delta_v)^{-1/d}v\ \le\ x^\ast\ \le\ (1-\delta_v)^{-1/d}v .
\]
Contracting $\cA$ with these lower and upper vectors yields values below and above $b$ componentwise, so the order-preserving map started from the lower vector stays inside the bracket and converges to $x^\ast$. Exact integer arithmetic on the stored binary64 coefficients verified $\delta_v<1.072\times10^{-13}$ for the 12 original systems and $\delta_v<3.476\times10^{-14}$ for the 96 additional systems. We also bracketed $\rho(\cB)$ directly: starting from $v=\one/n$, we computed the extreme ratios $l=\min_i(\cB v^d)_i/v_i^d$ and $u=\max_i(\cB v^d)_i/v_i^d$ and normalized $(\cB v^d)^{[1/d]}$ to unit $1$-norm \cite{NgQiZhou2009}, which gives $l\le\rho(\cB)\le u$ for positive arrays. Every array met $(u-l)/u\le10^{-13}$ within 10,000 iterations, and exact recomputation at the stored positive vectors gave bracket widths below $10^{-14}$ for the four original normalized tensors, with spectral radii approximately $0.999599079$, $0.989415652$, $0.999770712$ and $0.998681580$ in table order.

\phantomsection\label{sec:replay}
For each family and order, seed 1 initializes the generator, drawing the random array before $u$ when needed. The normalized tensor and $u$ stay fixed across $a$, and all methods share starts $x_0=10^{-4}w$ with independent uniform $w_i$ from seeds 100--109. Out of \chg{the} 600 classifications \chg{in Table~\ref{tab:replication}, covering five methods on 120 problems}, 16 for Newton and one for EW differed from the archive\chg{, all on paths where rounding error grew to the size of the iterate (Section~\ref{sec:causes})}. On the order-four sine tensor at $a=0.01$, both records give one EW hit: seed 104 converges in 48 updates with $\Rrel\approx1.91\times10^{-13}$ and $\err\approx8.02\times10^{-15}$. On the corresponding random tensor, the archive had zero hits while the rerun gained one for seed 104 (77 updates, $\Rrel\approx9.89\times10^{-11}$, $\err\approx4.98\times10^{-12}$).

\Needspace{311pt}
Across the reruns in Table~\ref{tab:replication}, all 60 order-three LS runs passed the residual test at mixed-sign endpoints, and all 60 order-four LS runs stopped at the step floor. Newton recorded 60 mixed-sign passes, 20 target hits, 20 cutoff exits and 20 budget exits. All 40 off-target EW passes lay within relative error $10^{-6}$ of $-x^\ast$, and all 58 unresolved EW runs hit the budget. Tightening the criteria retrospectively to $\err<10^{-8}$ within 200 updates cut Newton's hits from 20 to nine and left EW at 22. PTC and SC hit all 120 targets using 1,522 and 900 linear solves (including 140 and 80 retries) and 1,642 and 1,020 residual evaluations, respectively.
\begin{table}[H]\centering
\caption{Paired dense tests. Each triple counts target hits, other residual passes and failures of the residual test among ten starts. The scale $a$ multiplies the solution at fixed right-hand-side direction.}\label{tab:replication}
\begingroup\small\setlength{\tabcolsep}{3pt}\renewcommand{\arraystretch}{1.06}
\begin{tabular}{@{}lrrrrccccc@{}}
\toprule
Family & $m$ & $n$ & $a$ & $\|x^\ast\|_\infty$ & Newton & LS & EW & PTC & SC \\
\midrule
Sine & 3 & 100 & 0.01 & 0.1208 & 0/10/0 & 0/10/0 & 0/0/10 & 10/0/0 & 10/0/0 \\
Sine & 3 & 100 & 0.1 & 1.208 & 0/10/0 & 0/10/0 & 0/10/0 & 10/0/0 & 10/0/0 \\
Sine & 3 & 100 & 1 & 12.08 & 0/10/0 & 0/10/0 & 0/10/0 & 10/0/0 & 10/0/0 \\
\addlinespace[2pt]
Random & 3 & 100 & 0.01 & 0.08614 & 0/10/0 & 0/10/0 & 0/0/10 & 10/0/0 & 10/0/0 \\
Random & 3 & 100 & 0.1 & 0.8614 & 0/10/0 & 0/10/0 & 0/10/0 & 10/0/0 & 10/0/0 \\
Random & 3 & 100 & 1 & 8.614 & 0/10/0 & 0/10/0 & 0/10/0 & 10/0/0 & 10/0/0 \\
\addlinespace[2pt]
Sine & 4 & 40 & 0.01 & 0.05281 & 5/0/5 & 0/0/10 & 1/0/9 & 10/0/0 & 10/0/0 \\
Sine & 4 & 40 & 0.1 & 0.5281 & 5/0/5 & 0/0/10 & 10/0/0 & 10/0/0 & 10/0/0 \\
Sine & 4 & 40 & 1 & 5.281 & 0/0/10 & 0/0/10 & 0/0/10 & 10/0/0 & 10/0/0 \\
\addlinespace[2pt]
Random & 4 & 40 & 0.01 & 0.05172 & 4/0/6 & 0/0/10 & 1/0/9 & 10/0/0 & 10/0/0 \\
Random & 4 & 40 & 0.1 & 0.5172 & 6/0/4 & 0/0/10 & 10/0/0 & 10/0/0 & 10/0/0 \\
Random & 4 & 40 & 1 & 5.172 & 0/0/10 & 0/0/10 & 0/0/10 & 10/0/0 & 10/0/0 \\
\bottomrule
\end{tabular}
\endgroup\end{table}

\Needspace{430pt}
On the random tensor with seed 104, we tested sensitivity to summation order and start perturbations. Reordering floating-point sums can alter results even when the exact sum is identical \cite{Higham1993}. Reversing the order of paired entries in the first tensor contraction for $F$ and $J$, with inputs and linear solver unchanged, left $F(x_0)$ identical and changed $J(x_0)$ by $1.04\times10^{-23}$ in induced infinity norm. That change turned the 77-update hit into a 500-update exit; the other nine starts missed the target under both orders. \chg{In 1024-bit arithmetic, the orbit from the same stored data also misses the target (Section~\ref{sec:causes}), so the binary64 hit is a rounding artifact.} Next, keeping summation order fixed, we bumped each component of the seed-104 start up by one unit in the last place (maximum change $1.36\times10^{-20}$). Again the run exhausted 500 updates. The two paths diverged by more than $10^{-8}$ in infinity norm by update 30 (Figure~\ref{fig:sensitivity}). Both shifted matrices reached condition numbers near $8.32\times10^4$ at $k=31$, then stood at 289 and 321 at $k=50$, where the steps had infinity norms 0.688 and 0.767. At $k=51$, the residual $2$-norms jumped from about $1.68\times10^{-5}$ to 0.306 and 0.426, and the iterate separation jumped from $3.17\times10^{-5}$ to 0.0782, larger than the target norm 0.0517.
\Fig[.90]{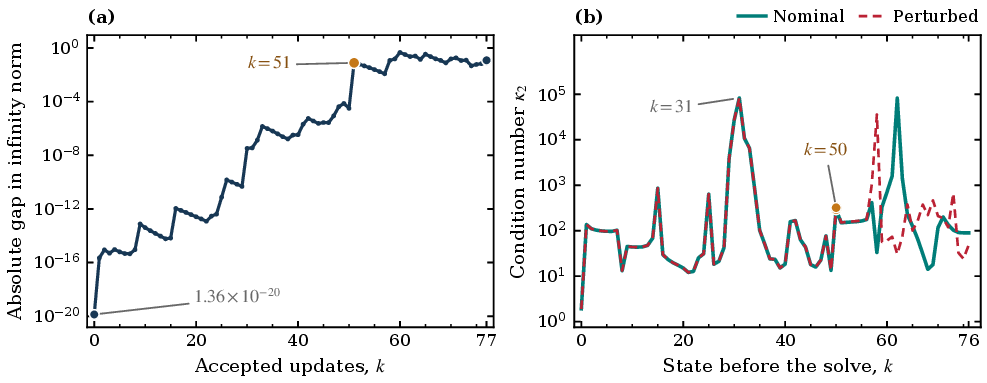}{EW on the random tensor with $(m,n,a)=(4,40,0.01)$ and start seed 104. Panel (a) compares iterates through the nominal endpoint. Panel (b) gives $\kappa_2(J+\diag F)$ before each common update. Gold markers link the separation at $k=51$ to the two condition numbers at $k=50$.}{fig:sensitivity}

\Needspace{227pt}
To separate tensor variation from right-hand-side variation, we crossed four random tensors (seeds 201--204) with four independent directions (seeds 301--304) at $n=12$ for each order, using three starts (seeds 100--102) per pair (48 runs per cell in Table~\ref{tab:crossed}). At order four, EW hit 21 targets at $a=0.01$ and none at the two larger scales. At $a=0.01$, hits ranged from three to eight per 12 runs across tensors and from three to nine across directions, so both factors affected the count at fixed scale. Because $n$ changed from 40 to 12, differences from Table~\ref{tab:replication} cannot be attributed solely to resampling.
\begin{table}[H]\centering
\caption{Random tensors at $n=12$ with independently varied right-hand-side directions. Triples follow Table~\ref{tab:replication}. Each group contains 16 tensor--direction pairs and three starts per pair.}\label{tab:crossed}
\begingroup\small\setlength{\tabcolsep}{7pt}\renewcommand{\arraystretch}{1.06}
\begin{tabular}{@{}rrccccc@{}}
\toprule
$m$ & $a$ & Newton & LS & EW & PTC & SC \\
\midrule
3 & 0.01 & 0/48/0 & 0/48/0 & 0/0/48 & 48/0/0 & 48/0/0 \\
3 & 0.1 & 0/48/0 & 0/48/0 & 0/48/0 & 48/0/0 & 48/0/0 \\
3 & 1 & 0/48/0 & 0/48/0 & 0/48/0 & 48/0/0 & 48/0/0 \\
\addlinespace[2pt]
4 & 0.01 & 23/0/25 & 0/0/48 & 21/0/27 & 48/0/0 & 48/0/0 \\
4 & 0.1 & 27/0/21 & 0/0/48 & 0/0/48 & 48/0/0 & 48/0/0 \\
4 & 1 & 0/0/48 & 0/0/48 & 0/0/48 & 48/0/0 & 48/0/0 \\
\bottomrule
\end{tabular}
\endgroup\end{table}
\FloatBarrier

\subsection{Root selection, shift length and step acceptance}\label{sec:traj}\label{sec:factorial}
Prescribing $x^\ast=c\one$ lets us compare runs directly with the limiting iterates of Proposition~\ref{prop:mtensor}. We tested sine tensors with $(m,n)=(3,60)$ and $(4,30)$ from $x_0=10^{-4}w$ (seed 0). At order three with $c=1$, EW reached $\|F(x_4)\|_2\approx8.75\times10^{-14}$ with $\err(4)\approx2$ (all components near $-1$), while full Newton converged in 20 updates to a mixed-sign root with components in $[-0.11764,0.11630]$. At order four, full Newton crossed the iterate cutoff on the first step for both targets, with $\|x_1\|_\infty\approx2.77\times10^8$ ($c=1$) and $3.46\times10^{10}$ ($c=5$). Removing the cutoff and raising the budget to 1,000 updates let Newton hit $c=1$ in 482 updates ($\err\approx1.55\times10^{-15}$), while $c=5$ still exhausted the budget. A nonpositive second EW iterate does not rule out convergence to the positive root: on a separate sine tensor with $m=6$, $n=5$, $c=1$ and $x_0=0$, $x_2$ fell within $1.3\times10^{-15}$ of $-\one/3$, yet by update 10 the components were near $2.11456$ and at update 19 the error was $8.17\times10^{-14}$, with the largest shifted-matrix condition number $\kappa_2$ along the orbit about 121.

\Needspace{415pt}
Figure~\ref{fig:traj} compares component ranges, residuals and target errors of EW and SC on the order-three and order-four problems. At $m=4$ and $c=1$, the limiting EW iterates are $-\one$ and $\one$, and EW hit the target in four updates. In the same $\tau\downarrow0$ limit, the first SC trial approaches $\one$; from the sampled start, SC took four, three and six updates in panels (a)--(c). At $c=5$, EW ended at $k=60$ with components in $[-67.80265,-67.80256]$ and $\|F\|_2=1.82\times10^4$, matching the sign of the step in \eqref{eq:ray}.
\Fig[.95]{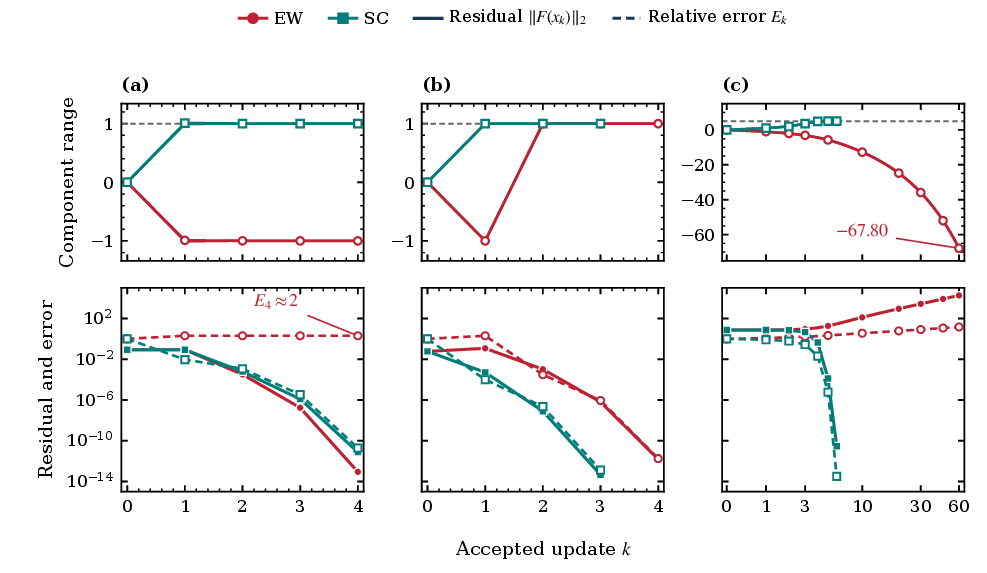}{Component extrema (top), unweighted residual $2$-norm (solid curves below) and relative target error $E_k=\err(k)$ (dashed curves below). Circles denote EW, squares denote SC and the gray line marks $c$. The pairs $(m,c)$ are (a) $(3,1)$, (b) $(4,1)$ and (c) $(4,5)$. Panel (c) uses a $\log(1+k)$ horizontal scale for the full 60-update window.}{fig:traj}
\FloatBarrier

\Needspace{292pt}
To separate sign, length and step acceptance, we ran all eight combinations from Section~\ref{sec:guard} on the three uniform problems across seeds 0--9 (240 runs, Table~\ref{tab:ablation}). At order three, every signed shift converged to $-\one$ and every absolute-residual shift converged to $+\one$. Both signs hit the target at order four with $c=1$. With $c=5$, both signed fixed-length variants hit the update budget, whereas the signed relative shift hit the target in 12 updates. For the nonnegative shift, switching to relative length cut the update count from ten to six. Only one of the 120 guarded runs triggered a retry (the failed signed fixed-length run at $c=5$, seed 1); every guarded hit kept $\beta=1$ throughout. \chg{Because default SC differs from EW in sign, length and guard, comparing them directly bundles all three changes. The unguarded $|F_i|$ row with fixed length isolates sign alone; Section~\ref{sec:causes} extends this test to 1,076 problems.}
\begin{table}[H]\centering
\caption{Effect of numerator, length and guard on root selection. Fixed length is one and relative length is $\max(1,|x_i|)$. The guard uses $g=10$ and \eqref{eq:down}. Each block reports target hits, mean accepted updates among hits and total rejected trials. A dash indicates no hits within 300 updates.}\label{tab:ablation}
\begingroup\small\setlength{\tabcolsep}{3.5pt}\renewcommand{\arraystretch}{1.06}
\begin{tabular}{@{}lll*{3}{rrr}@{}}
\toprule
& & & \multicolumn{3}{c}{$m=3,\ c=1$} & \multicolumn{3}{c}{$m=4,\ c=1$} & \multicolumn{3}{c}{$m=4,\ c=5$} \\
\cmidrule(lr){4-6}\cmidrule(lr){7-9}\cmidrule(lr){10-12}
Shift & Scale & Guard & Hits & $\bar k$ & Rej. & Hits & $\bar k$ & Rej. & Hits & $\bar k$ & Rej. \\
\midrule
$F_i$ & Fixed & Off & 0/10 & -- & 0 & 10/10 & 4.0 & 0 & 0/10 & -- & 0 \\
$F_i$ & Fixed & On & 0/10 & -- & 0 & 10/10 & 4.0 & 0 & 0/10 & -- & 1 \\
$F_i$ & Relative & Off & 0/10 & -- & 0 & 10/10 & 4.0 & 0 & 10/10 & 12.0 & 0 \\
$F_i$ & Relative & On & 0/10 & -- & 0 & 10/10 & 4.0 & 0 & 10/10 & 12.0 & 0 \\
\midrule
$|F_i|$ & Fixed & Off & 10/10 & 4.1 & 0 & 10/10 & 3.0 & 0 & 10/10 & 10.0 & 0 \\
$|F_i|$ & Fixed & On & 10/10 & 4.1 & 0 & 10/10 & 3.0 & 0 & 10/10 & 10.0 & 0 \\
$|F_i|$ & Relative & Off & 10/10 & 4.1 & 0 & 10/10 & 3.0 & 0 & 10/10 & 6.0 & 0 \\
$|F_i|$ & Relative & On & 10/10 & 4.1 & 0 & 10/10 & 3.0 & 0 & 10/10 & 6.0 & 0 \\
\bottomrule
\end{tabular}
\endgroup\end{table}

At $m=4$ and $c=5$, the guarded signed relative shift succeeds because the fourth trial reverses direction and clears the guard. From $t_0=0$, \eqref{eq:ray} gives $-1$, $-2.02439$, $-4.51355$ and $12.11113$; the full linear solves match these four values to within $1.8\times10^{-13}$ in maximum norm. The denominator flips sign on the fourth trial, giving residual ratio $7.61212$. Across the ten perturbed starts in Figure~\ref{fig:guard}, this ratio lies in $[7.6199,7.6237]$. Lowering $g$ from 10 to 8 keeps all ten 12-update hits. At $g=7.6$, every run rejects the fourth trial, logs two total rejections and hits the iterate cutoff at update 210. For seed 0, raising $\beta$ from 1 to 4 lowers $\kappa_2$ of the fourth trial matrix from about 440.3 to 42.7, drops the residual ratio to 1.658 and moves the components into $[-6.168,-6.167]$; a second rejection at $k=7$ raises $\beta$ to 16. Better conditioning on the retry still sends the orbit away from the target.
\Fig[.80]{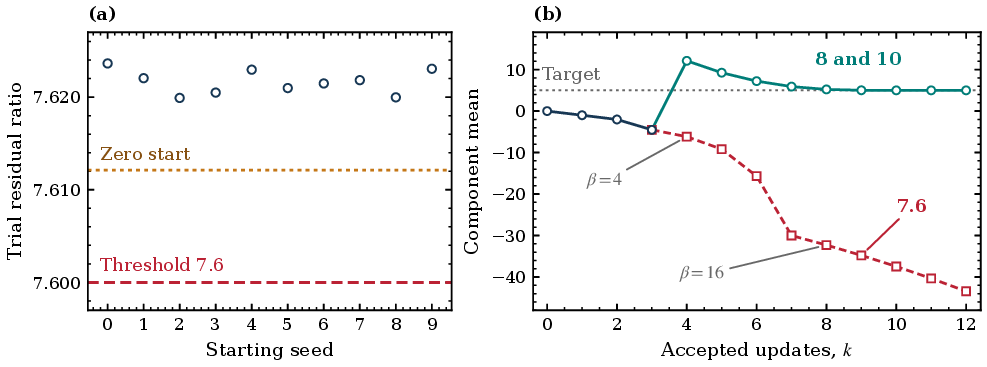}{Signed relative shift. (a) Fourth trial ratios, zero-start prediction and acceptance limit. (b) Component mean for seed 0 through update 12. The curves for $g=8$ and $g=10$ coincide. Lower-path weights apply after retries.}{fig:guard}
\FloatBarrier

\subsection{Solution magnitude and scaling of the starting point}\label{sec:mag}\label{sec:controls}
To vary target magnitude at fixed shape, we set $b=a^d(\one+u)$ on the sine tensors with $(m,n)=(3,60)$ and $(4,30)$, using ten equally spaced values of $\log_{10}a$ on $[-2.6,0.4]$ (order three) and $[-2.2,0.75]$ (order four). Seed 1 generated $u$, and all methods, including DW, used the same ten starts (seeds 100--109) at every scale. The Section~\ref{sec:dense} references satisfied $\|F(x^\ast)\|_2/\|b\|_2<2.37\times10^{-14}$ across both sweeps, and componentwise negative initial residuals confirmed $x_0\le T_a(x_0)$ for DW. At order three, Newton and LS passed the residual test at mixed-sign points on all 100 runs. At order four, Newton logged nine hits, 49 budget exits and 42 cutoff exits\chg{, most of which converged once the budget was raised and the cutoff removed (Section~\ref{sec:causes})}. All 100 standard LS runs hit the step floor; 83 ended without an accepted step, including all 70 runs at the seven largest magnitudes. Initial normalized slopes $F^TJs/\|F\|_2^2$ were within $10^{-14}$ of $-1$, and the smallest trial length was $2^{-26}\approx1.49\times10^{-8}$. Lowering the floor to $10^{-20}$ (trials down to $2^{-66}\approx1.36\times10^{-20}$) let every order-four run take at least one step, but 68 still stopped at the floor and 32 hit the budget. In 6,270 of 13,889 accepted steps, $1-2\cdot10^{-4}t$ rounded to $1$, and $\|F\|_2$ was unchanged in 3,486 updates, weakening any check of actual decrease at those lengths.

\Needspace{387pt}
At the smallest order-four magnitude, three EW outcomes differed from the archive: seeds 102 and 104 lost hits while seed 105 gained one, moving the EW total across both orders from 44 to 43 of 200. \chg{In the same study, 17 of 200 Newton outcomes differed from the archive, all at order four.} Reversing the contraction order as in Section~\ref{sec:replay} turned the seed-105 hit (77 updates) into a 200-update budget exit; the other nine starts missed under both orders. \chg{In 1024-bit arithmetic, none of seeds 102, 104 or 105 hits the target within 200 updates, so both archived hits and the rerun hit are rounding artifacts. The only 1024-bit hit is seed 103, which binary64 misses (Section~\ref{sec:causes}).} Across the ten magnitudes in Table~\ref{tab:mag}, EW hit the order-three target only at the fourth sample; of the other 90 runs, 60 ended near $-x^\ast$, one passed at a mixed-sign point and 29 hit the budget. At order four, EW logged 33 hits and 67 budget exits. Both SC lengths and DW hit all 200 targets.
\begin{table}[H]\centering
\caption{Positive targets reached per ten starts at each magnitude. N denotes full Newton and LS$^\prime$ lowers the LS step floor to $10^{-20}$. The final column applies separately to SC with each length and to DW, at both orders. Each entry uses the same residual and target-error tests.}\label{tab:mag}
\begingroup\small\setlength{\tabcolsep}{3.8pt}\renewcommand{\arraystretch}{1.06}
\begin{tabular}{@{}r rrrr rrrrr c@{}}
\toprule
 & \multicolumn{4}{c}{$m=3,\ n=60$} & \multicolumn{5}{c}{$m=4,\ n=30$} & Both orders \\
\cmidrule(lr){2-5}\cmidrule(lr){6-10}\cmidrule(l){11-11}
$j$ & $\|x^\ast\|_\infty$ & N & LS & EW & $\|x^\ast\|_\infty$ & N & LS & LS$^\prime$ & EW & SC, DW \\
\midrule
1 & 0.02988 & 0 & 0 & 0 & 0.03294 & 3 & 0 & 0 & 1 & 10 \\
2 & 0.06436 & 0 & 0 & 0 & 0.07007 & 1 & 0 & 0 & 2 & 10 \\
3 & 0.1387 & 0 & 0 & 0 & 0.1490 & 2 & 0 & 0 & 10 & 10 \\
4 & 0.2988 & 0 & 0 & 10 & 0.3170 & 0 & 0 & 0 & 10 & 10 \\
5 & 0.6436 & 0 & 0 & 0 & 0.6743 & 2 & 0 & 0 & 10 & 10 \\
6 & 1.387 & 0 & 0 & 0 & 1.434 & 1 & 0 & 0 & 0 & 10 \\
7 & 2.988 & 0 & 0 & 0 & 3.051 & 0 & 0 & 0 & 0 & 10 \\
8 & 6.436 & 0 & 0 & 0 & 6.489 & 0 & 0 & 0 & 0 & 10 \\
9 & 13.87 & 0 & 0 & 0 & 13.80 & 0 & 0 & 0 & 0 & 10 \\
10 & 29.88 & 0 & 0 & 0 & 29.36 & 0 & 0 & 0 & 0 & 10 \\
\bottomrule
\end{tabular}
\endgroup\end{table}

To inspect transitions between adjacent samples, we inserted three equally spaced $\log_{10}a$ points inside five intervals: after rows 3 and 4 of Table~\ref{tab:mag} at order three, and after rows 1, 2 and 5 at order four (150 additional EW runs). In ascending order, the six new order-three hit counts were $0,0,2,10,0,0$, with the last two groups converging to $-x^\ast$; the nine order-four counts were $1,0,3,10,10,0,9,10,10$, with all ten starts hitting at $\|x^\ast\|_\infty\approx0.1022$ and $0.1490$ yet all ten hitting the budget at the intermediate norm $0.1234$. At fixed $x_0$, varying $a$ changes both $x_0/a$ and $a\lambda$ (Section~\ref{sec:scaling}), so we inspected the early steps of 70 trajectories to see where paths diverged. At order three, $x_1<0$ in every run at target norms $0.2466$, $0.2988$, $0.3619$ and $0.4385$; the counts with $x_2>0$ were $2,10,9,0$ against $2,10,10,0$ final hits, so the sign of $x_2$ tracked most outcomes without deciding every limit. At order four, the split occurred at step seven. Across all ten runs at norm $0.1234$, $x_6>0$ and $\kappa_2(J(x_6))<110$, whereas $H_6=J(x_6)+\diag(F(x_6))$ had $\kappa_2(H_6)\in[3.21\times10^3,1.97\times10^4]$ and $\|s_6\|_\infty\in[33,204]$; at the neighboring norms $0.1022$ and $0.1490$, $\kappa_2(H_6)<149$ and $\|s_6\|_\infty<0.503$. With $\sigma$ the smallest singular value of $H_6$ and $u,v$ its unit singular vectors, the rank-one term $-v(u^TF(x_6))/\sigma$ matched all ten large steps to relative $2$-norm error below $6\times10^{-5}$. A single singular direction drove the excursion, though these discrete samples do not trace continuous basin boundaries.

\Needspace{420pt}
Figure~\ref{fig:mag} plots EW outcomes and mean SC updates across the original grid. Fixed and relative SC took identical update counts at the first six magnitudes; at the last four, relative length saved $(1,4,11,27)$ updates at order three and $(2,5,12,27)$ at order four for every start. Over all 100 runs per order, fixed and relative SC used 1,231 and 801 solves (1,331 and 901 residual calls) at order three, and 1,180 and 720 solves (1,280 and 820 residual calls) at order four—mean savings of 4.30 and 4.60 updates.
\Fig[.85]{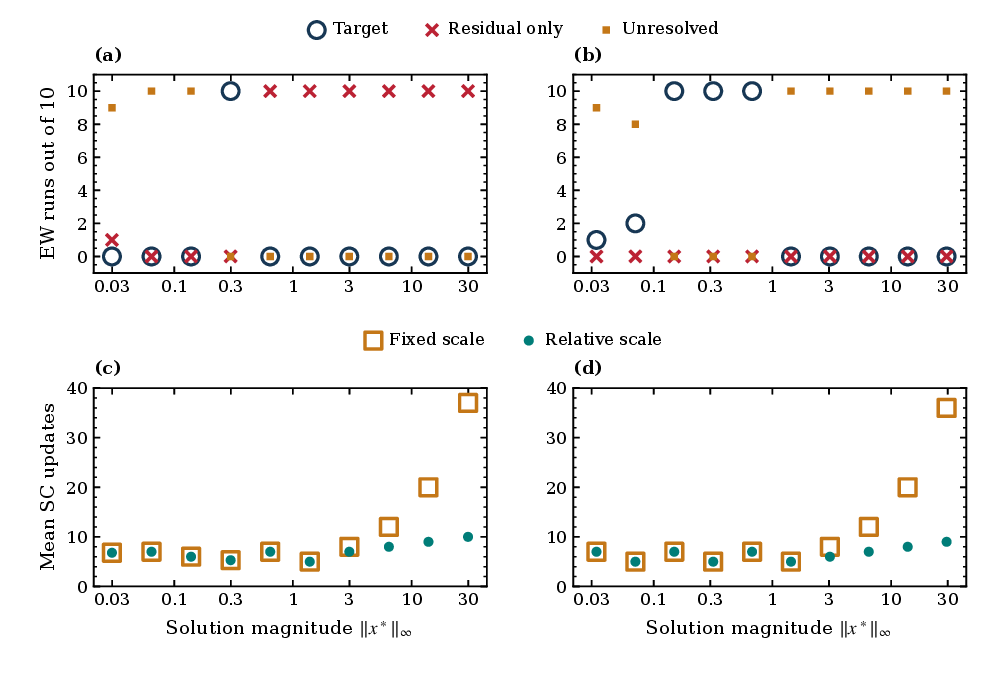}{Paired sine problems at order three (a,c) and order four (b,d). Panels (a) and (b) give EW target hits, other residual passes and unresolved runs at each of ten magnitudes. Panels (c) and (d) give mean SC updates over the same ten starts per point. Nested symbols indicate coincident values without vertical displacement.}{fig:mag}

\FloatBarrier

\Needspace{76pt}
DW passed both tests in 2,131 updates at order three and 2,167 at order four for every start on the original grid. Here $k$ DW steps use $k$ map evaluations and $k+1$ residual calls ($d$ tensor--vector contractions each, no linear solves), whereas a dense Newton-type run with $N_F$ residual calls and $N_J$ Jacobian assemblies uses $dN_F+(d-1)N_J$ contractions plus linear solves, with retries reusing $J$; because these operations differ in cost, counts alone do not rank wall-clock time. To decouple start scaling from shift scaling, we used uniform sine tensors with $(m,n)=(3,32)$ and $(4,16)$ and $c=10^{j/3}$ ($j=-9,\ldots,3$). With $\xi=10^{-4}w$ (seeds 100--109), a fixed start $x_0=\xi$ gives $y_0=\xi/c$, whereas $x_0=c\xi$ holds $y_0=\xi$; both keep unit shift parameters. Adding $\lambda=1/c$ (EW) or $\ell_0=c$ (SC) also holds the normalized shift parameter or length floor at one, and all EW and SC runs used cutoff $10^8c$. Because DW already obeys \eqref{eq:dw}, it isolates start scaling alone. All 520 DW runs hit the target, taking 1,791 (order three) and 1,974 (order four) updates with $x_0=c\xi$, and 1,791--1,795 and 1,974--1,975 with fixed $x_0=\xi$.

\Needspace{442pt}
For EW, scaling $x_0$ alone raised hits from 2 to 13 of 130 at order three and from 41 to 84 at order four (Figure~\ref{fig:scaling}). Scaling $\lambda$ as well locked in the branch across every scale: all 130 order-three runs hit $-\one$ and all 130 order-four runs hit $+\one$, each in four updates. SC hit all 780 targets across the three settings, taking four (order three) and three (order four) updates when $\ell_0$ was scaled. On the fully rescaled runs, $\max_k\|x_k/c-y_k^{(c=1)}\|_\infty$ stayed below $8.1\times10^{-14}$ for EW and $6.45\times10^{-15}$ for SC, confirming that \eqref{eq:scale} preserves whichever branch is selected.
\Fig[.91]{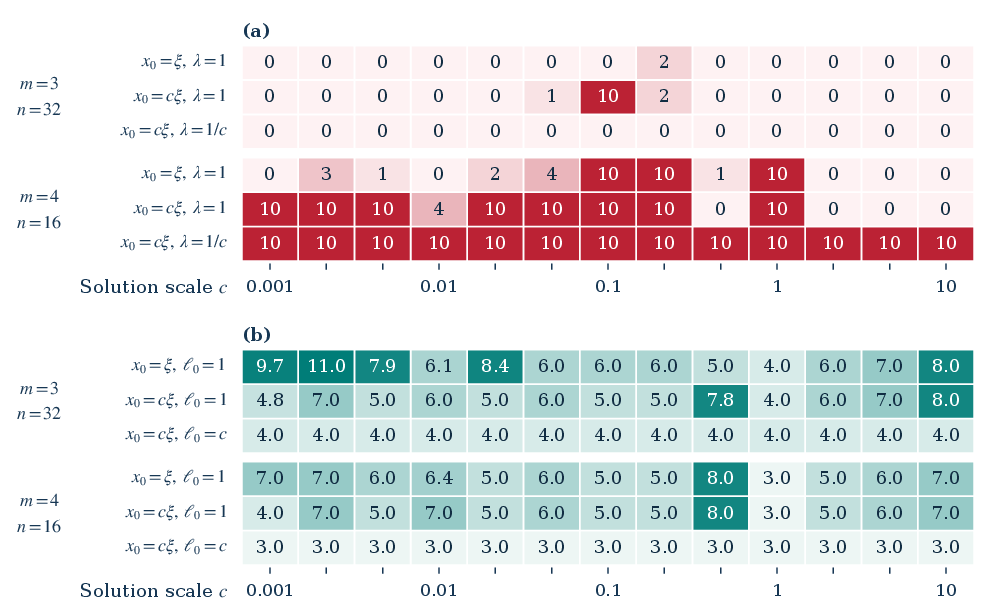}{EW positive-target counts (top) and mean SC updates (bottom) for ten starts per cell. With $\xi$ fixed across scales, the rows within each order give a fixed start, a scaled start and a scaled start with a matched EW parameter or SC length floor.}{fig:scaling}
\FloatBarrier

\Needspace{135pt}
\subsection{Least squares, homotopy and the starting point}\label{sec:global}
To compare starting points and sign constraints at a common target scale, we fixed $x^\ast=\one$ and tested $n=24,48,96$ for $m=3$ and $n=12,24,32$ for $m=4$. Each size used the sine tensor, four random tensors (seeds 0--3) and a cyclic tensor whose row $i$ assigns weight $\exp(-\sum_{j=2}^m|q_j|)$ to $(i,i+q_2,\ldots,i+q_m)$ for $q_j\in\{-1,0,1\}$ modulo $n$. The cyclic array was averaged over all mode permutations, and all three families were normalized as in Section~\ref{sec:dense}. Small starts $x_0=10^{-4}w$ ($w_i\sim U[0,1)$) used seeds 1000--1003 for both deterministic tensors and seed $1000+i$ for random tensor $i$ (36 starts per order). We also tested each of the 18 distinct tensors per order from the diagonal start $b^{[1/d]}$, which solves $x^{[d]}=b$ without knowing $x^\ast$; both start sets satisfy $F(x_0)<0$. To check for replication bias, we also compared one small start per tensor (seed 1000 on deterministic tensors).

For least squares, we minimized $\|F\|_2^2/2$ using SciPy's \texttt{least\_squares} \cite{Virtanen2020,SciPyLS} with analytic Jacobians and Jacobian column scaling: unconstrained trust-region reflective (TRF), Levenberg--Marquardt (LM), and bound-constrained TRF with $x\ge0$ (TRF+). Function, step and gradient tolerances were $10^{-12}$ with a 500-evaluation cap; EW, SC and LS allowed 350 updates, and DW allowed 20,000. Regardless of internal stopping flags, a target hit required $\Rrel\le10^{-10}$ and $\err<10^{-6}$. We counted residual and Jacobian calls separately, since the least-squares interface does not expose linear-solve counts. The diagonal start also supplies the $t=0$ positive solution for Han's coefficient homotopy (HC) \cite{Han2017}:
\[
 H(x,t)=(1-t)x^{[d]}+t\cA x^d-b,\qquad
 H_x\,\dot{x}=x^{[d]}-\cA x^d,\qquad 0\le t\le1 .
\]
Each stage took an Euler predictor and up to 12 Newton corrections, with initial and maximum step $\Delta t=1/8$. A stage was accepted if the predictor and all corrected iterates stayed positive and the final residual met $\|H\|_2\le10^{-10}\|F(x_0)\|_2$; failure halved $\Delta t$, and success doubled it up to $1/8$. All 36 paths finished in eight stages with zero retries, using 33--36 linear solves (including predictors). Across all 36 diagonal starts (including failures), median residual and Jacobian call counts were $(9,9)$ for TRF, $(13,11)$ for LM, $(11.5,11)$ for TRF+ and $(8,6)$ for SC; SC used a median of seven linear solves and DW used a median of 1,488 map evaluations. Per-call costs differ across methods, and outcome counts depend on both starts and tolerances.

\Needspace{319pt}
Table~\ref{tab:global} summarizes both initializations on the same 36 tensors; HC has no small-start entry because $t=0$ fixes its start at $b^{[1/d]}$. From small positive starts at order three, EW hit $-\one$ on all 36 runs, while LS, TRF and LM each passed the residual test at 36 mixed-sign points. At order four, every small-start LS run stopped at the step floor, and every unconstrained TRF and LM run stopped on its cost-change criterion. Using one small start per tensor did not change any classification. On the matched 36-tensor comparison, switching to $b^{[1/d]}$ raised hits from 0 to 23 for TRF, 26 for LM and 22 for TRF+, whereas order-four EW hits dropped from 18 to 6. SC and DW hit every target from both starts.
\begin{table}[H]\centering
\caption{Target hits, other residual passes and unresolved endpoints, in that order, for 792 runs on the same 36 tensors. Each triple totals 36 for small starts and 18 for diagonal starts.}\label{tab:global}
\begingroup\small\setlength{\tabcolsep}{4pt}\renewcommand{\arraystretch}{1.06}
\begin{tabular*}{\linewidth}{@{\extracolsep{\fill}}lcccc@{}}
\toprule
 & \multicolumn{2}{c}{Small random start} & \multicolumn{2}{c}{Diagonal start} \\
\cmidrule(lr){2-3}\cmidrule(lr){4-5}
Method & $m=3$ & $m=4$ & $m=3$ & $m=4$ \\
\midrule
EW & 0/36/0 & 36/0/0 & 2/11/5 & 6/0/12 \\
SC & 36/0/0 & 36/0/0 & 18/0/0 & 18/0/0 \\
LS & 0/36/0 & 0/0/36 & 14/4/0 & 13/0/5 \\
TRF & 0/36/0 & 0/0/36 & 10/4/4 & 13/0/5 \\
LM & 0/36/0 & 0/0/36 & 13/5/0 & 13/0/5 \\
TRF+ & 0/0/36 & 0/0/36 & 10/0/8 & 12/0/6 \\
DW & 36/0/0 & 36/0/0 & 18/0/0 & 18/0/0 \\
HC & -- & -- & 18/0/0 & 18/0/0 \\
\bottomrule
\end{tabular*}
\endgroup\end{table}

\Needspace{305pt}
Figure~\ref{fig:global} compares terminal residual ratios against the $10^{-10}$ threshold. At order three, every small-start TRF and LM endpoint below the threshold had mixed signs. TRF+ blocked those endpoints, but its smallest residual ratio from a small start exceeded 0.77. At order four, the smallest ratio for unconstrained TRF and LM from small starts exceeded 0.49. Four order-three TRF runs from $b^{[1/d]}$ missed the residual threshold (ratios $1.35\times10^{-10}$ to $1.39\times10^{-9}$) even though their target errors were below $6.87\times10^{-10}$.
\Fig[.94]{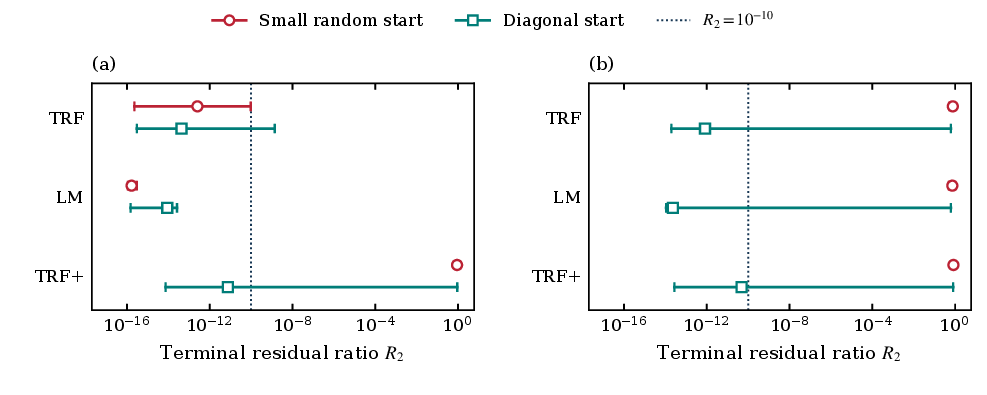}{Terminal residual ratios for (a) order three and (b) order four. Lines span the observed range and symbols mark medians over 36 small starts or 18 diagonal starts. The vertical line marks the residual threshold.}{fig:global}
\FloatBarrier
\Needspace{180pt}
\subsection{Larger sparse systems with nonuniform solutions}\label{sec:large}
To test root selection on larger systems with nonuniform targets, we built two sparse families whose row-stochastic matrix $P$ is independent of the target shape. In the ring family, row $i$ couples neighbors $i\pm1\pmod n$. In the mixture family, each row picks three distinct columns uniformly from the other $n-1$ indices. Selected entries get independent weights in $[1,2)$ before row normalization. With $d=m-1$,
\[
 \cA x^d=x^{[d]}-\cB x^d,\qquad
 \cB x^d=
 \begin{cases}
  0.6\,P x^{[d]} & \text{(ring)},\\
  0.6\,(Px)^{[d]} & \text{(mixture)}.
 \end{cases}
\]
The ring couples pure powers, whereas expanding the mixture creates mixed monomials. Both yield a nonnegative semi-symmetric $\cB$ with row sums $0.6$, so $\cA$ is a strong M-tensor. Setting $x^\ast=cv$ with $v_i\sim U[1,1.1)$ and $b=\cA(x^\ast)^d$ gives $b_i\ge c^d(1-0.6\cdot1.1^d)>0$ for all three orders tested.

For each family, we made 12 independent draws at every $(m,n)\in\{3,4,5\}\times\{128,256,512\}$. Each draw fixed $P$, $v$ and $x_0=10^{-4}w$ ($w_i\sim U[0,1)$) across all methods and scales $c\in\{0.5,1,2\}$. Every start had $F(x_0)<0$, giving 216 draws, 648 paired problems and 1,944 runs. Unit-parameter EW and default SC used sparse LU; DW used $\eta=1$. Runs allowed 200 updates and required $\Rrel\le10^{-10}$ and $\err<10^{-8}$ for a hit. We checked both sparse actions and Jacobians against explicit tensors at $n=5$. On every draw, we also compared $J(z)u$ against the complex-step approximation \cite{Martins2003} $\operatorname{Im}F(z+\mathrm{i}hu)/h$ ($h=10^{-25}$, $z_i,u_i\sim U[-1,1)$); the maximum infinity-norm discrepancy divided by $\max(1,\|\operatorname{Im}F(z+\mathrm{i}hu)/h\|_\infty)$ stayed below $4.26\times10^{-16}$. Extended-precision rowwise checks gave $\delta_{x^\ast}<3.44\times10^{-15}$ under the Section~\ref{sec:dense} definition.

At $n=512$, we sampled the first, second and last trial matrices $H$ across all 432 EW and SC runs, estimating $\kappa_\infty(H)=\|H\|_\infty\|X\|_\infty$ via $HX=I$. In the 24 EW runs that hit the budget ($m=4$, $c=2$), first-trial estimates were below $3.26$, while second-trial estimates ranged from about $674$ to $9.16\times10^6$—compared with values below $14.7$ in the other 192 EW runs. All sampled SC estimates stayed below $5.31$. \chg{Section~\ref{sec:causes} links these nearly singular second systems to the one-sided drift that ends all 72 unresolved runs.} Across the same matrices, median fill-in $(\mathrm{nnz}(L)+\mathrm{nnz}(U)-n)/\mathrm{nnz}(H)$ was $1.66$ on rings and $19.41$ on mixtures. Median SuperLU factorization times (five repeats per matrix, equal weight, excluding assembly and condition checks) were $0.154$ ms on rings and $2.90$ ms on mixtures, with single-RHS solve times of $13.0$ and $82.5$ $\mu$s.

\Needspace{317pt}
Both sparse families produced identical outcome counts at every order and scale (Table~\ref{tab:large}). At orders three and five, all 432 EW runs passed the residual test within relative infinity-norm error $1.81\times10^{-10}$ of $-x^\ast$. At order four, EW hit all 144 targets at $c=0.5$ and $1$, and exhausted the budget on all 72 runs at $c=2$. SC and DW hit all 648 positive targets, taking 4--8 updates for SC and 45--46 for DW. These counts apply to the chosen coupling strength ($0.6$) and narrow target-shape range $[1,1.1)$.
\begin{table}[H]\centering
\caption{Sparse systems pooled over the three dimensions. Each EW triple gives target hits, other residual passes and unresolved runs among 36 draws. SC and DW pool both families (72 cases per row). Medians count accepted updates on target hits.}\label{tab:large}
\begingroup\small\setlength{\tabcolsep}{3pt}\renewcommand{\arraystretch}{1.06}
\begin{tabular*}{\linewidth}{@{\extracolsep{\fill}}ccrrrrrr@{}}
\toprule
 & & \multicolumn{2}{c}{EW outcomes} & \multicolumn{2}{c}{SC} & \multicolumn{2}{c}{DW} \\
\cmidrule(lr){3-4}\cmidrule(lr){5-6}\cmidrule(lr){7-8}
$m$ & $c$ & Ring & Mixture & Hits & Median $k$ & Hits & Median $k$ \\
\midrule
3 & 0.5 & 0/36/0 & 0/36/0 & 72 & 7 & 72 & 46 \\
3 & 1 & 0/36/0 & 0/36/0 & 72 & 4 & 72 & 46 \\
3 & 2 & 0/36/0 & 0/36/0 & 72 & 6 & 72 & 46 \\
\addlinespace[2pt]
4 & 0.5 & 36/0/0 & 36/0/0 & 72 & 8 & 72 & 46 \\
4 & 1 & 36/0/0 & 36/0/0 & 72 & 4 & 72 & 46 \\
4 & 2 & 0/0/36 & 0/0/36 & 72 & 5 & 72 & 46 \\
\addlinespace[2pt]
5 & 0.5 & 0/36/0 & 0/36/0 & 72 & 6 & 72 & 46 \\
5 & 1 & 0/36/0 & 0/36/0 & 72 & 5 & 72 & 46 \\
5 & 2 & 0/36/0 & 0/36/0 & 72 & 6 & 72 & 46 \\
\bottomrule
\end{tabular*}
\endgroup\end{table}
\FloatBarrier
\subsection{Sensitivity to the shift parameters and arithmetic precision}\label{sec:paramsens}
To test parameter sensitivity on a fixed tensor, we used two right-hand sides on the order-four sine tensor at $n=30$: the uniform case \chg{$x^\ast=c\one$ with $c=5$}, and the nonuniform case $b=0.1^3(\one+u)$ (seed 1, Section~\ref{sec:dense}), whose binary64 reference has $\|x^\ast\|_\infty\approx0.5221$ and $\delta_{x^\ast}<7.5\times10^{-14}$. The two cases differ in both scale and direction of $b$. Both used $x_0=10^{-4}w$ (seeds 0--9), a 300-update budget, the $10^8$ iterate cutoff, and hit thresholds $\Rrel\le10^{-10}$ and $\err<10^{-6}$ across all 800 runs (including repeated defaults). In binary64, we varied one parameter at a time around $(g,\beta_0,\ell_0)=(10,1,1)$, testing $g\in\{1.25,2,4,7,7.6,8,10,20\}$ and $\{0.25,0.5,1,2,4\}$ for both $\beta_0$ and $\ell_0$, where $\beta_0$ also sets the lower bound on subsequent weights. On both problems, the signed relative shift missed all ten starts at $g=7.6$ and hit all ten at $g=8$. Across the five limits $g\le7.6$, 90 of 100 signed runs hit the iterate cutoff; the other ten (all nonuniform runs at $g=1.25$) hit the update budget. SC hit all 160 targets across the eight $g$ values, needing one retry and six accepted updates on the nonuniform problem at the three smallest limits versus eight accepted updates and zero retries at the five larger limits.

\Needspace{285pt}
SC hit every target in the $\beta_0$ and $\ell_0$ sweeps, but optimal settings differed between the two right-hand sides (Figure~\ref{fig:paramsens}). Raising $\beta_0$ from 1 to 2 increased mean linear solves from six to ten on the uniform problem while cutting them from eight to four on the nonuniform problem. Across the five length floors, the minimum of four solves occurred at $\ell_0=4$ for the uniform case and $\ell_0=0.5$ for the nonuniform case.
\Fig[.88]{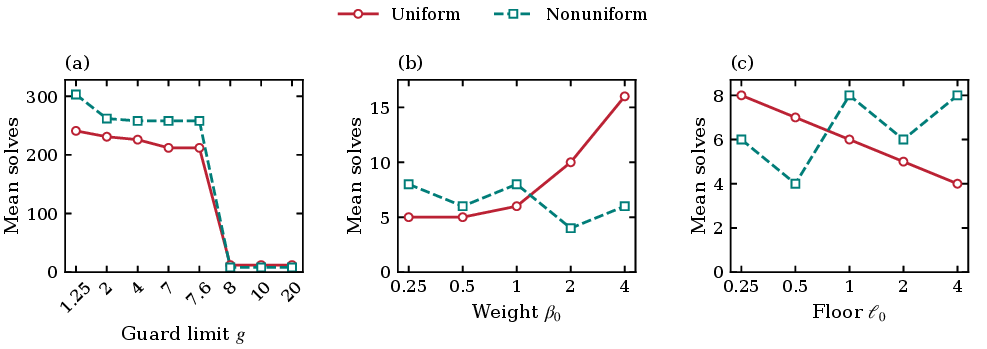}{Mean linear solves per start, including retries and runs that reached the iterate cutoff or update budget. Panel (a) varies the guard for the signed relative shift. Panels (b) and (c) vary the SC weight and length floor, respectively. Each marker represents ten starts, with settings equally spaced for display.}{fig:paramsens}
\FloatBarrier

With default SC settings, we tested seven stopping tolerances $t$ in binary32 and binary64. Each run checked $\Rrel\le t$ in the working precision used for contractions, norms, guard checks and pivoted LU. For binary32, the original coefficients, $b$ and $x_0$ were rounded once on input; endpoint $\Rrel$ and $\err$ were then recomputed in binary64 against the unrounded data. At $t=10^{-5}$, all 20 binary32 runs passed internally, but 16 exceeded $10^{-5}$ on reevaluation (Table~\ref{tab:paramsens}). For $t\le10^{-6}$, every binary32 run hit the update budget, with reevaluated residual ratios between about $9.77\times10^{-6}$ and $1.71\times10^{-5}$. In binary64, the nonuniform runs at $t=10^{-8}$ already had $\err<2.1\times10^{-10}$, yet all ten needed one more update to clear the fixed residual test.
\begin{table}[H]\centering
\caption{SC outcomes at each working tolerance $t$ and precision. Stops count internal residual passes and hits count endpoints satisfying both fixed tests, each out of 20. The last two columns in each group give the largest residual ratio and relative error reevaluated in binary64.}\label{tab:paramsens}
\begingroup\small\setlength{\tabcolsep}{3pt}\renewcommand{\arraystretch}{1.06}
\begin{tabular*}{\linewidth}{@{\extracolsep{\fill}}lrrrrrrrr@{}}
\toprule
 & \multicolumn{4}{c}{Binary32} & \multicolumn{4}{c}{Binary64} \\
\cmidrule(lr){2-5}\cmidrule(lr){6-9}
$t$ & Stops & Hits & $R_2$ & $E_\infty$ & Stops & Hits & $R_2$ & $E_\infty$ \\
\midrule
$10^{-3}$ & 20 & 0 & $4.7\times10^{-5}$ & $1.3\times10^{-5}$ & 20 & 0 & $4.2\times10^{-5}$ & $1.2\times10^{-5}$ \\
$10^{-4}$ & 20 & 0 & $4.7\times10^{-5}$ & $1.3\times10^{-5}$ & 20 & 0 & $4.2\times10^{-5}$ & $1.2\times10^{-5}$ \\
$10^{-5}$ & 20 & 0 & $1.6\times10^{-5}$ & $1.4\times10^{-6}$ & 20 & 10 & $9.7\times10^{-10}$ & $2.1\times10^{-10}$ \\
$10^{-6}$ & 0 & 0 & $1.7\times10^{-5}$ & $2.3\times10^{-6}$ & 20 & 10 & $9.7\times10^{-10}$ & $2.1\times10^{-10}$ \\
$10^{-8}$ & 0 & 0 & $1.7\times10^{-5}$ & $2.3\times10^{-6}$ & 20 & 10 & $9.7\times10^{-10}$ & $2.1\times10^{-10}$ \\
$10^{-10}$ & 0 & 0 & $1.7\times10^{-5}$ & $2.3\times10^{-6}$ & 20 & 20 & $4.0\times10^{-12}$ & $3.5\times10^{-14}$ \\
$10^{-12}$ & 0 & 0 & $1.7\times10^{-5}$ & $2.3\times10^{-6}$ & 20 & 20 & $4.1\times10^{-14}$ & $4.7\times10^{-15}$ \\
\bottomrule
\end{tabular*}
\endgroup\end{table}
\FloatBarrier
\begin{added}
\Needspace{120pt}
\subsection{Rounding, termination and the role of the guard}\label{sec:causes}

\paragraph{Rounding along a path.}
On the same stored problems and starts, differentiating the full step $G(x)=x-H(x)^{-1}F(x)$ for Newton or EW gives
\[
 DG(x)=H^{-1}\bigl(H-J-K\bigr),\qquad
 K=\begin{cases}
 d(d-1)\,\cA x^{d-2}s & \text{(Newton)},\\
 d(d-1)\,\cA x^{d-2}s+\diag(s)J & \text{(EW)},
 \end{cases}
\]
where $s=-H^{-1}F$ and $\cA x^{d-2}s$ contracts $d-1$ trailing modes. Whenever an iterate nears a singularity of $H$, $H^{-1}$ amplifies prior errors. Modeling per-step rounding errors as independent with standard deviation $u\|x_{k+1}\|_\infty$ ($u=2^{-53}$) in each component gives the covariance recursion
\[
 C_{k+1}=DG(x_k)\,C_k\,DG(x_k)^T+u^2\|x_{k+1}\|_\infty^2I,\qquad C_0=u^2\diag(x_0)^2 .
\]
We define the predicted relative error as the largest standard deviation divided by $\|x_k\|_\infty$ and halt the recursion once it exceeds one, where linearization breaks down. The model omits linear-solve errors; normwise relative backward errors never exceeded $4.5\times10^{-15}$, so error growth comes from map sensitivity rather than solve inaccuracy.

\Needspace{330pt}
Replaying all 640 Newton and EW runs from Tables~\ref{tab:replication} and~\ref{tab:mag} (240 from Table~\ref{tab:replication} and 400 from Table~\ref{tab:mag}, distinct from the 600 five-method runs in Section~\ref{sec:replay}) reproduced every recorded outcome and update count. Compared with the archive, 17 classifications changed in the first group (16 Newton, 1 EW) and 20 in the second (17 Newton, 3 EW), totaling 37. All 37 fall among the 172 paths whose predicted relative error reached one; none of the other 468 paths changed (Figure~\ref{fig:rounding}(a)). At order three, all 111 EW residual passes had predicted error below $10^{-13}$. At order four, 53 of 55 EW hits stayed below $1.3\times10^{-5}$; the two exceptions are seed 104 in Table~\ref{tab:replication} and seed 105 at the smallest magnitude of Table~\ref{tab:mag}. For Newton, 28 of 29 order-four hits exceeded predicted error one (including 19 of 20 in Table~\ref{tab:replication}). Those 29 endpoints pass both residual and error tests and are valid roots, but rounding decides which starts converge within the budget: every one of those 29 paths took a step with infinity norm above 600 and needed 50 to 478 updates to return (versus at most 48 updates and steps below 3.3 on the 53 well-conditioned EW hits). On 28 of them, accumulated error reached the iterate scale before late local convergence damped it out. Across the archive comparison, Newton gained 16 hits and lost 17, shifting its total only from 30 to 29.
\NewFig[.97]{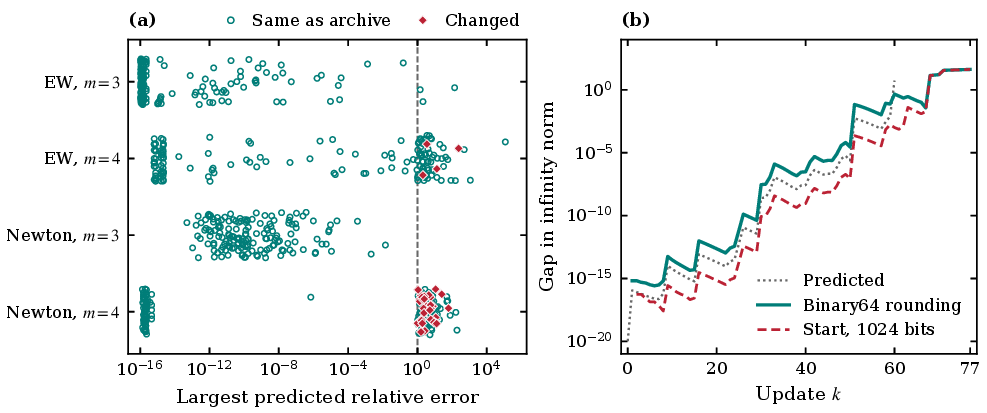}{(a) Largest predicted relative error along each of 640 paths, with 160 paths per row. The recursion stops at the first value above one (dashed line). Diamonds mark classifications that differ from the archive. Vertical offsets within a row separate the points. (b) EW on the random tensor with $(m,n,a)=(4,40,0.01)$ and start seed 104. The solid curve compares binary64 with the 1024-bit orbit. The dashed curve compares two 1024-bit orbits whose starting components differ by one unit in the last place of binary64. The dotted curve is the prediction for binary64.}{fig:rounding}

To remove rounding, we ran EW in 512-bit and 1024-bit arithmetic on the stored binary64 data. Across all 14 orbits checked at both precisions, outcomes, update counts and iterates agreed to binary64 accuracy. On the random tensor at $a=0.01$, both the nominal seed-104 orbit and the perturbed start exhaust 500 updates. The binary64 hit at update 77 happens only after the trajectory leaves the exact orbit, with separation exceeding $10^{-8}$ at update 30 and $10^{-2}$ at update 51 (Figure~\ref{fig:rounding}(b)). The two 1024-bit orbits diverge at the same rate, confirming that the sensitivity belongs to the exact EW map. Among the ten starts for this tensor, only seed 107 hits in high precision (108 updates), whereas binary64 misses it; both precisions give one hit in ten, but on different starts. This separation tracks the poles of the map: for these symmetric tensors, $H_k$ is symmetric, so a change in its number of negative eigenvalues between $x_k$ and $x_{k+1}$ means the connecting segment crosses a singularity of $H$. Through update 60, the gap grew by more than a factor of five on ten steps after the first, and all ten coincided with an eigenvalue sign change entering or leaving the iterate, compared with 30 of all 59 steps.

\paragraph{How unresolved runs end.}
We re-ran all 154 unresolved EW runs and 131 unresolved Newton runs from Tables~\ref{tab:replication} and~\ref{tab:mag} with 3,000 updates and no iterate cutoff. None of the EW runs recovered. All 105 order-four runs ended with every component below $-2505$, decreasing componentwise on at least the last 2,764 steps, with the fastest component moving at $-1.00$ per update (the far-field rate $-1/\lambda$). The 49 order-three runs also drifted away at unit rate to $\|x_k\|_\infty\ge3018$, though some components increased. Proposition~\ref{prop:farfield} accounts for unit drift where the residual dominates $J$; rows with small leading residuals can move at other rates. By contrast, 122 of 131 unresolved Newton runs reached the positive target within 2,770 updates, including 59 of 62 cutoff exits. Order-four Newton failures mostly reflected the cutoff and budget, whereas EW failures did not.

The 72 unresolved sparse runs at $m=4$ and $c=2$ behaved the same way. Near $x_1\approx-\one$, \eqref{eq:ray} predicts a uniform second step of $-1.5$, but the nearly singular second matrix produced steps with infinity norms from $2.7$ to $2.8\times10^4$. From update 638 onward, every step decreased all components in all 72 runs; by update 3,000, every component was below $-923$ and still falling, with linear-solve backward errors below $1.4\times10^{-15}$. Because this drift need not stay inside the cone of Proposition~\ref{prop:drift}, these runs provide numerical evidence of divergence rather than a proof for those starts.

\Needspace{250pt}
\paragraph{Sign versus guard.}
Table~\ref{tab:guard} separates shift sign, length and acceptance rule across 1,076 problems from the dense, magnitude, initialization and sparse studies. With fixed unit length and no guard, changing $F_i$ to $|F_i|$ raised target hits from 253 to 1,066. Adding the guard to the signed shift lowered hits to 214. With the nonnegative shift, 212 guarded runs logged at least one rejection, yet unguarded runs missed only ten targets at fixed length and six at relative length—all at the smallest order-three magnitude of Table~\ref{tab:mag}. Shift sign therefore drives nearly all of the gain, while the guard resolves the remaining ten cases and lowers accepted update counts.
\begin{table}[H]\redlabel\centering
\caption{\chg{Target hits for each combination of sign, guard and length on the same problems and starts. The last three columns pool all 1,076 problems and count other residual passes, failures of the residual test and runs with at least one rejected trial. The first row is EW and the last row is the default SC.}}\label{tab:guard}
\begingroup\small\chgcolor\setlength{\tabcolsep}{5pt}\renewcommand{\arraystretch}{1.06}
\begin{tabular}{@{}lllrrrrrrrr@{}}
\toprule
Shift & Guard & Length & Dense & Magnitude & Initial & Sparse & Total & Other root & No pass & Rejecting \\
 & & & (120) & (200) & (108) & (648) & (1,076) & & & \\
\midrule
$F_i$ & Off & Fixed & 22 & 43 & 44 & 144 & 253 & 580 & 243 & 0 \\
$F_i$ & On & Fixed & 20 & 10 & 40 & 144 & 214 & 639 & 223 & 316 \\
\midrule
$|F_i|$ & Off & Fixed & 120 & 190 & 108 & 648 & 1,066 & 6 & 4 & 0 \\
$|F_i|$ & On & Fixed & 120 & 200 & 108 & 648 & 1,076 & 0 & 0 & 212 \\
$|F_i|$ & Off & Relative & 120 & 194 & 108 & 648 & 1,070 & 6 & 0 & 0 \\
$|F_i|$ & On & Relative & 120 & 200 & 108 & 648 & 1,076 & 0 & 0 & 212 \\
\bottomrule
\end{tabular}
\endgroup\end{table}
\FloatBarrier
\end{added}
\Needspace{135pt}
\section{Conclusion}\label{sec:conclusion}
For $m\ge3$ and $b>0$, the unit EW matrix at the origin is $-\diag(b)$ and the first iterate is $-\one$. With $x^\ast=\one$, all sufficiently small positive starts converge to $-\one$ at odd orders and to $+\one$ at order four. For a fixed tensor, this sign selection holds uniformly over a neighborhood of the reference start and right-hand side, even as the root shifts with $b$. Along an invariant line, a specific target magnitude makes the second linear system inconsistent although the first is invertible. For $x-c=0$, a positive exponential weight introduces a pole at $c-1/\lambda$, below which every start diverges to $-\infty$.

Across the numerical benchmarks, residual convergence to an unintended root is distinct from termination with a large residual. On both sparse families, SC and DW hit all 648 positive targets, whereas EW passed the residual test near $-x^\ast$ on all 432 odd-order runs. On dense order-three problems, unconstrained TRF and LM reached mixed-sign roots from small positive starts; imposing $x\ge0$ excluded those roots but still allowed exits with large residuals. Initialization changed the hit rate across methods, and binary32 input rounding and arithmetic prevented reevaluated residuals from meeting tight tolerances.

\chg{Individual classifications from Newton or EW are reproducible only while the predicted rounding error stays well below the iterate. Odd-order root selection meets that condition by a wide margin, whereas the isolated order-four hits at the smallest magnitudes do not. Unresolved EW runs drift away from the roots rather than converging slowly, while most unresolved order-four Newton runs recover once the cutoff is removed and the budget raised. Finally, shift sign accounts for almost all of the gap between EW and SC; the guard was needed only on the smallest order-three target.}

When $x^\ast$ is unknown, reporting the unweighted residual together with the minimum component of the final iterate and the termination reason avoids mistaking a negative or mixed-sign root for the positive solution. For positive iterates with $b>0$, the componentwise residual enclosure of Section~\ref{sec:dense} certifies accuracy without a reference solution. \chg{On orbits with repeated near-singular solves, reporting the predicted rounding error of Section~\ref{sec:causes} indicates whether the outcome is determined by the exact map.} Our sparse experiments used a single coupling strength and a narrow range of target shapes, the dense experiments used moderate dimensions, and the precision study tested two right-hand sides on one tensor. Basin sizes, singular roots and broader parameter choices remain open, and the empirical performance of SC carries no global convergence guarantee.

\section*{Data and code availability}
All code and scripts developed for this study will be made publicly available through the corresponding author's GitHub repository upon acceptance of the manuscript. 
\section*{Use of generative AI}
The authors used AI tools to improve readability, check grammar, format LaTeX code, and assist with post-processing scripts. The authors take full responsibility for the accuracy and integrity of the manuscript, code and reported results.
\FloatBarrier
\setlength{\bibsep}{2pt plus .8pt}
\renewcommand{\bibfont}{\fontsize{9.6}{11.1}\selectfont}
\begingroup
\bibliographystyle{unsrtnat}
\bibliography{references}
\endgroup
\end{document}